\pdfoutput=1
\documentclass[3p]{elsarticle}
\usepackage{lmodern}
\usepackage{amsmath,amssymb,amsfonts,bm,mathtools,amsthm}
\usepackage{algorithm,algpseudocode}
\usepackage[T1]{fontenc}
\usepackage{xcolor}
\usepackage{tikz}
\usepackage[labelformat=simple]{subcaption}

\usepackage[breakable]{tcolorbox}
\usetikzlibrary{arrows.meta}
\usepackage[unicode,colorlinks,linkcolor=blue!55!black]{hyperref}
\usepackage{bookmark}
\usepackage[nameinlink]{cleveref}

\crefformat{equation}{#2(#1)#3}
\crefrangeformat{equation}{#3(#1)#4--#5(#2)#6}
\crefmultiformat{equation}{#2(#1)#3}{ and #2(#1)#3}{, #2(#1)#3}{, and #2(#1)#3}
\Crefformat{equation}{Equation~#2(#1)#3}
\Crefrangeformat{equation}{Equations~#3(#1)#4--#5(#2)#6}
\Crefmultiformat{equation}{Equations~#2(#1)#3}{ and~#2(#1)#3}{, #2(#1)#3}{, and~#2(#1)#3}
\crefname{assumption}{Assumption}{Assumptions}
\crefname{algorithm}{Algorithm}{Algorithms}
\crefname{section}{Section}{Sections}
\crefname{appendix}{}{}
\Crefname{appendix}{}{}
\crefname{theorem}{Theorem}{Theorems}
\crefname{lemma}{Lemma}{Lemmas}
\crefname{corollary}{Corollary}{Corollaries}
\crefname{conjecture}{Conjecture}{Conjectures}
\crefname{counterexample}{Counterexample}{Counterexamples}
\crefname{figure}{Figure}{Figures}
\crefname{table}{Table}{Tables}

\makeatletter
\renewcommand\appendix{\par
  \setcounter{section}{0}%
  \setcounter{subsection}{0}%
  \gdef\thefigure{\@Alph\c@section.\arabic{figure}}%
  \gdef\thetable{\@Alph\c@section.\arabic{table}}%
  \gdef\thesection{\appendixname~\@Alph\c@section}%
  \gdef\theHsection{Appendix.\@Alph\c@section}%
  \crefalias{section}{appendix}%
  \addtocontents{toc}{\string\let\string\numberline\string\tmptocnumberline}{}{}
}
\makeatother

\theoremstyle{definition}
\newtheorem{assumption}{Assumption}

\newtheorem{counterexample}{Counterexample}
\theoremstyle{plain}
\newtheorem{theorem}{Theorem}
\newtheorem{lemma}{Lemma}

\newtheorem{conjecture}{Conjecture}
\theoremstyle{remark}
\newtheorem*{remark}{Remark}
\hypersetup{pdftitle={On the Convergence of the (1+1) Evolution Strategy with 1/5 Success Rule for Smooth Nonconvex Optimization}, pdfauthor={Xiaoyu He}}

\begin{document}

\begin{frontmatter}

\title{On the Convergence of the $(1+1)$ Evolution Strategy with $1/5$ Success Rule for Smooth Nonconvex Optimization}

\author{Xiaoyu He}
\ead{hexy73@mail.sysu.edu.cn}
\address{School of Software Engineering, Sun Yat-sen University}

\begin{abstract}
We study the $(1+1)$ evolution strategy with the $1/5$ success rule for minimizing an $L$-smooth function $f:\mathbb{R}^n\to\mathbb{R}$ bounded from below.
Under global smoothness and lower boundedness, without assuming bounded sublevel sets, we establish via a Gaussian coupling and Lyapunov analysis that from any initial point, any positive initial step size, and any fixed adaptation rate, the gradient norms vanish along a subsequence almost surely.
Moreover, the expected number of iterations to reach $\|\nabla f(x)\|<\epsilon$ has a leading term of order $O(nL/\epsilon^2)$, matching the best-known rate for zeroth-order smooth nonconvex optimization while adapting the step size purely from pairwise comparisons without knowing $L$ or $\epsilon$.
As an extension, when $f$ additionally satisfies the Polyak--\L{}ojasiewicz condition with parameter $\mu$, the objective values converge almost surely to the global minimum, and the expected number of iterations to reduce the optimality gap below $\epsilon$ has a leading term of order $O\bigl((nL/\mu)\log(1/\epsilon)\bigr)$.
This matches the lower bound for isotropic $(1+1)$ evolution strategies on the sphere in dimension and accuracy, as well as the best-known zeroth-order scaling in the condition number.
Both complexity bounds depend only logarithmically on the initial step size.
\end{abstract}


\end{frontmatter}

\section{Introduction}
\label{sec:introduction}
\label{sec:problem-setup}

We consider the unconstrained $n$-dimensional minimization problem
\begin{equation} \label{eq:problem-to-be-solved}
  \min_{x\in\mathbb R^n}f(x),
\end{equation}
and study its solution by the $(1+1)$ evolution strategy ($(1+1)$-ES) with the $1/5$ success rule, as summarized in \cref{alg:one-fifth-es}.
\begin{algorithm}[H]
\caption{$(1+1)$-ES with $1/5$ success rule}
\label{alg:one-fifth-es}
\begin{algorithmic}
\Require Objective function $f:\mathbb{R}^n \to \mathbb{R}$, initial solution $x_0\in \mathbb{R}^n$, initial step size $\sigma_0>0$, and a fixed step-size adaptation rate $\eta>0$
\For{$t=0,1,2,\ldots$}
  \State Draw $z_t\sim\mathcal N(0,I_n)$
  \State Set $y_t\gets x_t+\sigma_tz_t$
  \If{$f(y_t)<f(x_t)$}
    \State $x_{t+1}\gets y_t$
    \State $\sigma_{t+1}\gets\sigma_t e^{4\eta/5}$
  \Else
    \State $x_{t+1}\gets x_t$
    \State $\sigma_{t+1}\gets\sigma_t e^{-\eta/5}$
  \EndIf
\EndFor
\end{algorithmic}
\end{algorithm}

\Cref{alg:one-fifth-es} is purely comparison-based: it interacts with $f$ solely through pairwise comparisons $f(y_t)<f(x_t)$, without gradient evaluations or numerical objective values.
Each iteration is deemed successful if the trial point strictly improves upon the current iterate, and the step size is adapted accordingly via Rechenberg's classical $1/5$ success rule~\cite{rechenberg_evolutionsstrategie:_1973}: with adaptation rate $\eta>0$, the log step size increases by $4\eta/5$ on a success and decreases by $\eta/5$ on a failure.
This heuristic is designed to steer the success rate toward $1/5$: step sizes that are too small tend to succeed more often and grow, whereas step sizes that are too large are expected to fail more often and shrink.
Despite its simplicity, the rule exhibits strong empirical performance, raising the fundamental theoretical question of when and how its convergence can be rigorously established.

Extensive theoretical work has analyzed the $(1+1)$-ES with the $1/5$ success rule; we review these studies in \cref{sec:related-work}.
Across this literature, existing guarantees rest on two restrictive pillars.
First, regarding \emph{assumptions}, prior analyses typically impose geometric or compactness conditions on $f$, such as spherical~\cite{akimoto_drift_2018}, quadratic~\cite{morinaga_convergence_2021}, or (locally) strongly convex structure~\cite{morinaga_generalized_2019,morinaga_convergence_2024}, inner- and outer-ball regularity of sublevel sets~\cite{akimoto_global_2022}, or a compact initial sublevel set $\{x\in\mathbb R^n:f(x)\le f(x_0)\}$ with level sets of volume zero~\cite{glasmachers_global_2020}.
In these analyses, the initial sublevel set is bounded, and most quantitative results further assume a unique minimizer.
Second, regarding \emph{optimality measures}, convergence is correspondingly quantified through minimizer- or volume-dependent criteria, such as the distance $\|x_t-x_*\|$ to a unique minimizer, the existence of a stationary accumulation point, or the volume of the sublevel set $\{y\in\mathbb R^n:f(y)\le f(x_t)\}$.
As a result, asymptotic and nonasymptotic convergence guarantees on smooth nonconvex objectives without such geometric or compactness restrictions have remained open.

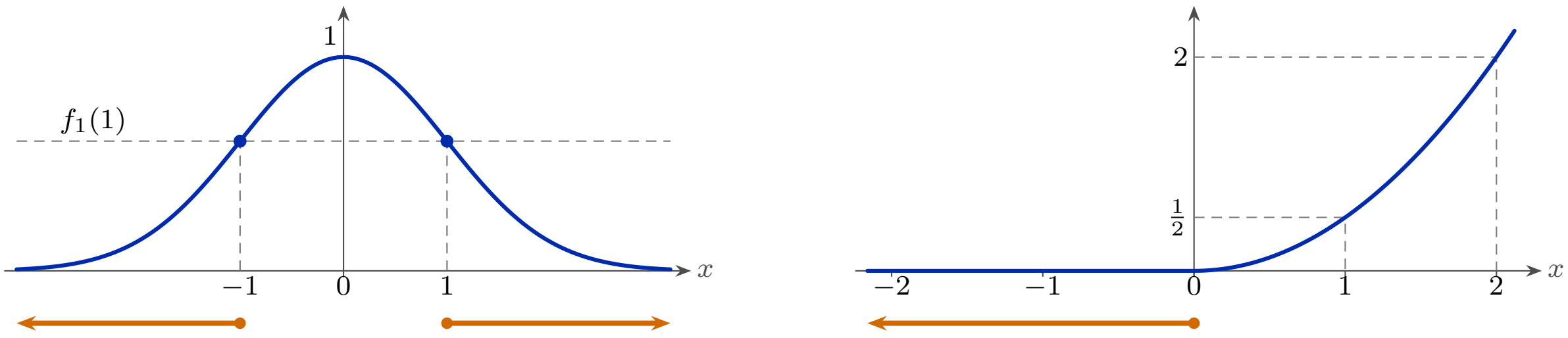
\begin{figure}[H]
\centering
\begin{subfigure}[t]{0.48\linewidth}
  \centering
\begin{tikzpicture}[
  font=\small,
  x=1.04cm,
  y=2.15cm,
  axis/.style={black!70,thin,-{Stealth[length=4.5pt]}},
  guide/.style={black!52,densely dashed,thin},
  objective/.style={blue!60!teal!85!black,line width=1.15pt,line cap=round},
  ray/.style={orange!82!black,line width=1.5pt,-{Stealth[length=5.5pt]}},
  tick/.style={font=\footnotesize,inner sep=1.5pt}
]
  \pgfmathsetmacro{\heightatone}{exp(-0.5)}
  \draw[axis] (-3.28,0) -- (3.36,0) node[right,tick] {$x$};
  \draw[axis] (0,-.03) -- (0,1.24);
  \draw[guide] (-3.16,\heightatone) -- (3.16,\heightatone);
  \node[above,tick] at (-2.42,\heightatone) {$f_1(1)$};
  \node[above left,tick] at (0,1.03) {$1$};
  \node[below,tick] at (0,0) {$0$};
  \foreach \s in {-1,1}{
    \draw[guide] (\s,0) -- (\s,\heightatone);
    \node[below,tick] at (\s,0) {$\s$};
    \draw[ray] (\s,-.245) -- ({3.16*\s},-.245);
    \fill[orange!82!black] (\s,-.245) circle (1.65pt);
  }
  \draw[objective] plot[domain=-3.16:3.16,samples=121] (\x,{exp(-\x*\x/2)});
  \foreach \s in {-1,1}
    \fill[blue!60!teal!85!black] (\s,\heightatone) circle (1.85pt);
\end{tikzpicture}
  \caption{$f_1(x)=e^{-x^2/2}\vphantom{\tfrac12}$}
  \label{fig:example-f1}
\end{subfigure}\hfill
\begin{subfigure}[t]{0.48\linewidth}
  \centering
\begin{tikzpicture}[
  font=\small,
  x=1.52cm,
  y=1.075cm,
  axis/.style={black!70,thin,-{Stealth[length=4.5pt]}},
  guide/.style={black!52,densely dashed,thin},
  objective/.style={blue!60!teal!85!black,line width=1.15pt,line cap=round},
  ray/.style={orange!82!black,line width=1.5pt,-{Stealth[length=5.5pt]}},
  tick/.style={font=\footnotesize,inner sep=1.5pt}
]
  \draw[axis] (-2.24,0) -- (2.30,0) node[right,tick] {$x$};
  \draw[axis] (0,-.06) -- (0,2.48);
  \draw[guide] (0,2) node[left,tick,black] {$2$} -- (2,2) -- (2,0);
  \draw[guide] (0,.5) node[left,tick,black] {$\tfrac12$} -- (1,.5) -- (1,0);
  \foreach \t in {-2,-1,0,1,2}{
    \draw[black!70,thin] (\t,0) -- ++(0,-.055);
    \node[below,tick] at (\t,0) {$\t$};
  }
  \draw[objective] (-2.16,0) -- (0,0) -- plot[domain=0:2.12,samples=61] (\x,{\x*\x/2});
  \draw[ray] (0,-.49) -- (-2.16,-.49);
  \fill[orange!82!black] (0,-.49) circle (1.65pt);
\end{tikzpicture}
  \caption{$f_2(x)=\tfrac12(\max\{x,0\})^2$}
  \label{fig:example-f2}
\end{subfigure}
\caption{Two simple one-dimensional problems excluded by prior convergence frameworks. (a) $f_1(x)=e^{-x^2/2}$ has no global minimizer and unbounded sublevel sets (orange rays mark $\{x:f_1(x)\le f_1(1)\}$). (b) $f_2(x)=\tfrac12(\max\{x,0\})^2$ attains its global minimum $0$ on the half-line $(-\infty,0]$ (orange ray), yielding a level set of infinite volume and unbounded initial sublevel sets.}
\label{fig:one-dimensional-examples}
\end{figure}

These two restrictions exclude even elementary problems, as illustrated by two one-dimensional examples in \cref{fig:one-dimensional-examples}.
Consider first $f_1(x)=e^{-x^2/2}$ initialized at $x_0=1$ in \cref{fig:example-f1}.
Because any step away from the origin strictly decreases $f_1$ and the Gaussian mutation moves away from the origin with probability at least $1/2$ at every iteration, $|x_t|$ diverges and $f_1(x_t)\to 0$ almost surely.
However, $f_1$ has no global minimizer and the iterates have no finite accumulation point, so existing optimality measures (whether based on the distance to a minimizer, accumulation points, or sublevel-set volume) break down.

Consider next $f_2(x)=\tfrac12(\max\{x,0\})^2$ in \cref{fig:example-f2}, which attains its global minimum $0$ on the entire half-line $(-\infty,0]$.
Starting from $x_0>0$, the $(1+1)$-ES reaches a global minimizer as soon as it samples a nonpositive trial point.
However, $f_2$ violates the assumptions of existing analyses: its global minimizers form an unbounded flat region of infinite volume, so the initial sublevel set is unbounded and the minimizer is not unique.

Motivated by these two examples, we analyze the $(1+1)$-ES with the $1/5$ success rule under the two standard assumptions of smooth nonconvex optimization~\cite{nesterov_introductory_2004}, namely global smoothness and lower boundedness, paired with a first-order stationarity measure.

\begin{assumption}[Smoothness]
\label{ass:global-smoothness} The function $f$ is differentiable, and there exists $L>0$ such that for all $x,y\in\mathbb R^n$,
\begin{equation}
\|\nabla f(x)-\nabla f(y)\|\le L\|x-y\|.
\label{eq:lipschitz-gradient}
\end{equation}
\end{assumption}

\begin{assumption}[Boundedness]
\label{ass:lower-bound} The objective function is bounded from below, i.e.,
\[
f_*:=\inf_{x\in\mathbb R^n}f(x)>-\infty.
\]
\end{assumption}

\Cref{ass:global-smoothness,ass:lower-bound} allow unbounded sublevel sets, flat regions of positive volume, non-isolated minimizers, and objectives with no finite minimizers, covering both examples in \cref{fig:one-dimensional-examples}.
Correspondingly, we measure progress toward first-order stationarity by the gradient norm: for $\epsilon>0$, we call $x\in\mathbb R^n$ an \emph{$\epsilon$-stationary point} if $\|\nabla f(x)\|<\epsilon$, and define the \emph{first hitting time}
\begin{equation}
\tau_\epsilon:=\inf\{t\ge0:\|\nabla f(x_t)\|<\epsilon\}
\quad(\inf\varnothing:=+\infty).
\label{eq:first-hitting-time}
\end{equation}

Studying the first-order convergence of \cref{alg:one-fifth-es} under only \cref{ass:global-smoothness,ass:lower-bound} poses a fundamental difficulty: without compactness or geometric restrictions, arbitrarily large steps can still succeed with high probability and expand rather than contract under the $1/5$ rule. To overcome this obstacle, we introduce a \emph{Gaussian coupling} argument that lower-bounds the expected objective decrease on large steps, together with a new Lyapunov function that couples the objective gap, the step-size deviation, and a first-order stationarity indicator. Building on these tools, we establish two main convergence guarantees for \cref{alg:one-fifth-es}:
\begin{itemize}
\item \emph{Global first-order convergence and iteration complexity (\cref{thm:almost-sure-gradient-liminf}).} Under \cref{ass:global-smoothness,ass:lower-bound}, for any $x_0\in\mathbb R^n$, any $\sigma_0>0$, and any fixed $\eta>0$, the iterates of \cref{alg:one-fifth-es} satisfy
\[
  \liminf_{t\to\infty}\|\nabla f(x_t)\|=0
  \qquad\text{almost surely},
\]
and for every $\epsilon>0$,
\[
  \mathbb E[\tau_\epsilon]
  =O\!\left(
    \frac{nL\Delta_0}{\epsilon^2}
    +\left|\log\frac{Ln\sigma_0}{\epsilon}\right|+1
  \right),
\]
where $\Delta_0:=f(x_0)-f_*$ is the initial objective gap and the implicit constant depends only on $\eta$. This leading $O(nL\Delta_0/\epsilon^2)$ complexity matches that of zeroth-order methods with predetermined step sizes~\cite{nesterov_random_2017,bergou_stochastic_2020}.

\item \emph{Linear convergence under the PL condition (\cref{thm:pl-linear-convergence}).} When $f$ additionally satisfies the Polyak--\L{}ojasiewicz (PL) inequality $\tfrac12\|\nabla f(x)\|^2\ge\mu(f(x)-f_*)$ for some $\mu>0$, the same algorithm satisfies $f(x_t)\to f_*$ almost surely, and for any fixed $\eta>0$ and $\epsilon\in(0,\Delta_0]$,
\[
  \mathbb E\bigl[\inf\{t\ge 0: f(x_t)-f_*<\epsilon\}\bigr]
  =O\!\left(
    \frac{nL}{\mu}\left(\log\frac{\Delta_0}{\epsilon}+1\right)
    +\left|\log\frac{Ln\sigma_0}{\sqrt{\mu\Delta_0}}\right|
  \right),
\]
where the implicit constant depends only on $\eta$. Unlike prior linear-convergence guarantees, this requires neither bounded sublevel sets nor isolated minimizers, and in particular covers \cref{fig:example-f2}.
\end{itemize}

\medskip
\noindent\textbf{Organization.} The remainder of the paper is organized as follows. \Cref{sec:related-work} reviews related theoretical work on evolution strategies and derivative-free optimization. \Cref{sec:one-step-estimates} presents our warmup analysis of per-iteration progress and step-size regimes. \Cref{sec:three-regime-analysis} analyzes the extreme step-size regimes, refutes symmetric large-step contraction, and bounds the expected objective decrease for large steps via a coupling argument. \Cref{sec:lyapunov-drift} constructs the Lyapunov function and proves \cref{thm:almost-sure-gradient-liminf}. \Cref{sec:pl-linear-convergence} extends the analysis to linear convergence under the PL condition (\cref{thm:pl-linear-convergence}), and \cref{sec:conclusion} concludes the paper. Detailed proofs are deferred to the appendices.

\medskip
\noindent\textbf{Notation.} We write $\langle x,y\rangle$ for the Euclidean inner product and $\|x\|=\sqrt{\langle x,x\rangle}$ for its norm. The gradient of $f$ is denoted by $\nabla f$. For $a\in\mathbb R$, $(a)_+=\max\{a,0\}$. For an event $E$, $\mathbb I\{E\}$ denotes its indicator. We use $\mathbb P\{E\}$ for probability and $\mathbb E[X]$ for expectation, with a conditioning history written after a vertical bar.
Let $\mathcal F_t=\sigma(z_0,\ldots,z_{t-1})$ be the history before iteration $t$. Given the initial solution $x_0$ and step size $\sigma_0$, $\mathcal F_t$ determines the current state $(x_t,\sigma_t)$. For an event $A$ and an integrable random variable $X$, we write
\[
\mathbb P_t\{A\}:=\mathbb P\{A\mid\mathcal F_t\},
\qquad
\mathbb E_t[X]:=\mathbb E[X\mid\mathcal F_t]
\]
for the conditional probability and conditional expectation given $\mathcal F_t$. Further conditioning is indicated after a vertical bar, as in $\mathbb E_t[X\mid z_t]:=\mathbb E[X\mid\mathcal F_t,z_t]$.

\section{Related Work}
\label{sec:related-work}
\label{subsec:comparison-prior-work}

Glasmachers~\cite{glasmachers_global_2020} studied the global convergence of the $(1+1)$-ES with success-based step-size adaptation on nonconvex functions.
The key idea is to measure progress by the volume of the sublevel set $\{y\in\mathbb R^n:f(y)\le f(x_t)\}$ associated with the current solution.
The analysis assumes that the objective function is continuously differentiable, the initial sublevel set is compact, and all level sets have volume zero.
Under these assumptions, Glasmachers proved that the sequence of iterates almost surely has a stationary accumulation point, focusing on asymptotic convergence rather than nonasymptotic iteration complexity.

Quantitative analyses of the $(1+1)$-ES with the $1/5$ success rule and its generalizations address both convergence rates and finite-time guarantees.
Early runtime analyses studied variants that update the step size periodically over fixed windows of iterations on spherical and ellipsoidal landscapes~\cite{hutchison_rigorous_2005,jagerskupper_how_2006,jagerskupper_algorithmic_2007}, while Auger and Hansen~\cite{auger_linear_2016} established linear convergence on scaling-invariant functions via the stability of a normalized Markov chain.
For per-iteration step-size adaptation as in \cref{alg:one-fifth-es}, continuous-space drift analyses have yielded bounds on the asymptotic rate of linear convergence~\cite{morinaga_convergence_2021,akimoto_global_2022,morinaga_convergence_2024} and on the expected first hitting time~\cite{akimoto_drift_2018,morinaga_generalized_2019,akimoto_global_2022}.
Up to a positive scaling factor, the Lyapunov functions in these drift analyses take the common form
\[
  \mathcal V(x_t,\sigma_t)
  =\underbrace{\log R(x_t)}_{\text{optimization error}}
  +\underbrace{v\,\operatorname{dist}\!\left(\log\frac{\sigma_t}{R(x_t)},[\log a,\log b]\right)}_{\text{step-size deviation}},
\]
where $v>0$, $0<a\le b$, and $\operatorname{dist}$ denotes the distance from a point to an interval.
Here the error measure $R(x_t)$ sets the scale for the step size, so the penalty vanishes throughout $[aR(x_t),bR(x_t)]$: Akimoto et al.~\cite{akimoto_drift_2018} used $R(x)=\|x-x_*\|$ on the sphere function; Morinaga et al.~\cite{morinaga_convergence_2021,morinaga_convergence_2024} used $R(x)=\sqrt{f(x)-f_*}$ on positive definite quadratic and locally strongly convex smooth functions; and Morinaga and Akimoto~\cite{morinaga_generalized_2019} and Akimoto et al.~\cite{akimoto_global_2022} used $R(x)=\operatorname{vol}(\{y\in\mathbb R^n:f(y)\le f(x)\})^{1/n}$ on strongly convex smooth functions and certain nonconvex functions with ball-regular sublevel sets.
In all these analyses, $R(x_t)$ must remain finite and well-defined in order to normalize $\sigma_t$, which need not hold under only \cref{ass:global-smoothness,ass:lower-bound}.

Beyond the $(1+1)$-ES, theoretical analyses of population-based evolution strategies, such as the $(\mu/\mu_w,\lambda)$-ES with recombination, typically study different step-size adaptation mechanisms (most notably cumulative step-size adaptation (CSA) or xNES updates rather than the $1/5$ success rule) and rely on distinct analytical tools, such as Markov-chain stability on scaling-invariant landscapes~\cite{auger_linear_2016,toure_global_2023}.

Finally, first-order convergence and $O(\epsilon^{-2})$-type complexity on smooth nonconvex objectives have also been established for related derivative-free methods that depart from the purely comparison-based $1/5$ rule.
One line of work augments adaptive evolution strategies or probabilistic direct search with a numerical sufficient-decrease acceptance condition $f(x_t)-f(y_t)\ge c\sigma_t^2$~\cite{diouane_globally_2015-1,gratton_direct_2015}.
Another line analyzes zeroth-order random search, including a $(1+1)$-ES variant with predetermined step sizes~\cite{he_distributed_2022} as well as Gaussian-smoothing and stochastic three-point methods~\cite{nesterov_random_2017,bergou_stochastic_2020}, under only global smoothness and lower boundedness, but using predetermined decaying step-size schedules or step sizes depending on $L$ and $\epsilon$ rather than comparison-based step-size adaptation.

\section{Warmup: Per-Iteration Progress and Step-Size Regimes}
\label{sec:one-step-estimates}

For convenience in the subsequent analysis, we restate the solution and step-size updates of \cref{alg:one-fifth-es} in algebraic form. At iteration $t$, we draw $z_t$ independently of $\mathcal F_t$ and generate the trial point $y_t$ via
\begin{equation}
z_t\sim\mathcal N(0,I_n),\qquad y_t=x_t+\sigma_tz_t.
\label{eq:gaussian-trial-point}
\end{equation}
The two updates then take the form
\begin{equation}
x_{t+1}=x_t+\sigma_tz_t \mathbb{I}\{f(y_t)<f(x_t)\},
\label{eq:position-and-step-size-update}
\end{equation}
and
\begin{equation}
\sigma_{t+1}=\sigma_t\exp\left(\eta(\mathbb{I}\{f(y_t)<f(x_t)\}-1/5)\right).
\label{eq:step-size-update}
\end{equation}
We begin with a warm-up lemma that provides hints about what an ``ideal'' step size should be.

\begin{lemma}[Per-iteration progress]
\label{lem:one-step-objective-decrease}
Under \cref{ass:global-smoothness}, the solution and step size maintained by \cref{alg:one-fifth-es} at iteration $t$ satisfy
\begin{equation}
\mathbb E_t[f(x_t)-f(x_{t+1})]
\ge\frac{Ln}{2}\sigma_t\left(\frac{3\|\nabla f(x_t)\|}{4Ln}-\sigma_t\right),
\label{eq:expected-objective-decrease-bound}
\end{equation}
\begin{equation}
\mathbb P_t\{f(x_{t+1})<f(x_t)\}
\ge\frac{1}{2}-\sqrt{\frac{Ln\sigma_t}{2\|\nabla f(x_t)\|}},
\label{eq:general-success-probability}
\end{equation}
\begin{equation}
\mathbb E_t[\log\sigma_{t+1}-\log\sigma_t]
=\eta\left(\mathbb P_t\{f(x_{t+1})<f(x_t)\}-1/5\right).
\label{eq:exact-log-step-drift}
\end{equation}
\end{lemma}

The proof is given in \cref{app:one-step-proof}. 
Specifically, \cref{eq:expected-objective-decrease-bound} lower-bounds the expected per-iteration objective decrease, \cref{eq:general-success-probability} provides a lower bound on the conditional success probability, and \cref{eq:exact-log-step-drift} characterizes the expected change in the log step size.
We observe from \cref{eq:expected-objective-decrease-bound} that $\sigma_t$ should ideally be kept at the scale $\Theta\left(\frac{\|\nabla f(x_t)\|}{Ln}\right)$. 
For instance, by setting $\sigma_t=\frac{\|\nabla f(x_t)\|}{4Ln}$, we obtain the classical sufficient-decrease step
\[
\mathbb E_t[f(x_t)-f(x_{t+1})] \ge \frac{\|\nabla f(x_t)\|^2}{16Ln}.
\]
We say this setting of $\sigma_t$ is ideal since the above matches gradient-based sufficient decrease~\cite[eq.~(1.2.13)]{nesterov_introductory_2004} up to a dimension-dependent factor. In practice, however, the algorithm adapts $\sigma_t$ solely via function-value comparisons and has no knowledge of $L$ or $\|\nabla f(x_t)\|$, so it cannot directly maintain this ideal scale. Consequently, two ``non-ideal'' cases can arise:
\begin{itemize}
\item \emph{Extremely small step sizes.} When $\sigma_t\ll\|\nabla f(x_t)\|/Ln$, \cref{eq:expected-objective-decrease-bound} still yields positive expected decrease, but the lower bound vanishes as $\sigma_t\to 0$. At such small scales, however, the lower bound in \cref{eq:general-success-probability} approaches $1/2>1/5$, and \cref{eq:exact-log-step-drift} drives $\log\sigma_t$ upward, preventing $\sigma_t$ from stalling near zero.
\item \emph{Extremely large step sizes.} When $\sigma_t\gg\|\nabla f(x_t)\|/Ln$, \cref{eq:expected-objective-decrease-bound} turns negative and no longer certifies decrease. Yet progress still holds via a dichotomy: if oversized steps fail frequently (success probability below $1/5$), then \cref{eq:exact-log-step-drift} shrinks $\log\sigma_t$ back down; conversely, if oversized steps still succeed with nonnegligible probability, they must either land near a stationary point or jump into substantially lower-valued regions, yielding a significant expected objective decrease.
\end{itemize}

The above analysis suggests that we should partition the step sizes into three regimes. 
Fix a tolerance $\epsilon>0$ and consider any iteration with $\|\nabla f(x_t)\|\ge\epsilon$. We introduce two \emph{step-size thresholds} as
\begin{equation}
\sigma_\epsilon^-:=\frac{\epsilon e^{-\eta}}{16Ln},\qquad \sigma_\epsilon^+:=\frac{\epsilon}{4Ln},
\label{eq:step-size-thresholds}
\end{equation}
and partition all step sizes $\sigma_t>0$ as
\begin{equation}
\begin{cases}
\text{\emph{small step-size regime}:} & \sigma_t\le\sigma_\epsilon^-,\\
\text{\emph{intermediate step-size regime}:} & \sigma_\epsilon^-<\sigma_t<\sigma_\epsilon^+,\\
\text{\emph{large step-size regime}:} & \sigma_t\ge\sigma_\epsilon^+.
\end{cases}
\label{eq:step-size-regimes}
\end{equation}

The upper threshold $\sigma_\epsilon^+$ ensures strictly positive expected decrease for every $\sigma_t\le\sigma_\epsilon^+$, since
\[
\mathbb{E}_t[f(x_t)-f(x_{t+1})]
\overset{\cref{eq:expected-objective-decrease-bound}}{\ge}
\frac{Ln}{2}\sigma_t\left(\frac{3\|\nabla f(x_t)\|}{4Ln}-\sigma_t\right)
\ge\frac{Ln}{2}\sigma_t\left(\frac{3\epsilon}{4Ln}-\sigma_\epsilon^+\right)
=\frac{\sigma_t\epsilon}{4}>0.
\]
Symmetrically, the lower threshold $\sigma_\epsilon^-$ ensures that the success probability exceeds $1/5$ for every $\sigma_t\le\sigma_\epsilon^-$, since
\[
\mathbb{P}_t\{f(x_{t+1})<f(x_t)\}
\overset{\cref{eq:general-success-probability}}{\ge}
\frac{1}{2}-\sqrt{\frac{Ln\sigma_t}{2\|\nabla f(x_t)\|}}
\ge\frac{1}{2}-\sqrt{\frac{Ln\sigma_\epsilon^-}{2\epsilon}}
=\frac{1}{2}-\sqrt{\frac{e^{-\eta}}{32}}>\frac{3}{10}>\frac{1}{5},
\]
so \cref{eq:exact-log-step-drift} drives $\log\sigma_t$ upward in the small regime. The factor $e^{-\eta}$ introduced in $\sigma_\epsilon^-$ guarantees
\begin{equation}
\sigma_\epsilon^- < \sigma_\epsilon^+ e^{-\eta},
\label{eq:threshold-separation}
\end{equation}
which leaves a non-negligible interval between the two thresholds. This is particularly useful as we will place a reference step size inside this interval to construct a potential function penalizing deviations of the step size from that reference; we shall detail this later in \cref{sec:lyapunov-drift}.

\section{Handling Extreme Step Sizes}
\label{sec:three-regime-analysis}

We analyze the two extreme step-size regimes introduced in \cref{sec:one-step-estimates}: small step sizes ($\sigma_t\le\sigma_\epsilon^-$) and large step sizes ($\sigma_t\ge\sigma_\epsilon^+$).

\subsection{Small Step Sizes: The Easy Case}
\label{sec:small-step-success}

The step-size dynamics in this regime is straightforward: if the step size is too small, then the success probability increases and drives the step size upward. The following lemma quantifies this increase using \cref{eq:general-success-probability,eq:exact-log-step-drift}.

\begin{lemma}[Small-step expansion]
\label{lem:small-step-success}
Under \cref{ass:global-smoothness}, if $\|\nabla f(x_t)\|\ge\epsilon$ and $0<\sigma_t\le\sigma_\epsilon^-$, then
\begin{equation}
\mathbb P_t\{f(x_{t+1})<f(x_t)\}\ge\frac{3}{10},
\label{eq:small-step-success-probability}
\end{equation}
\begin{equation}
\mathbb E_t[\log\sigma_{t+1}-\log\sigma_t]\ge\frac{\eta}{10}.
\label{eq:small-step-log-step-drift}
\end{equation}
\end{lemma}

The proof is given in \cref{app:small-step-proof}. \Cref{eq:small-step-success-probability} shows that the success probability in the small step-size regime is bounded strictly above the target rate $1/5$, so the log step size increases in expectation.
\Cref{eq:small-step-log-step-drift} further ensures that this expected increase is not negligible (at least $\eta/10$). In other words, the step size tends to grow exponentially fast and quickly exits the small step-size regime.

\subsection{Large Step Sizes: The Difficult Case}
\label{sec:large-step-difficulty}

Given the result in \cref{lem:small-step-success}, one might hope for a symmetric contraction property when the step size is large: even if we restrict attention to step sizes that are large relative to the current gradient scale $\|\nabla f(x_t)\|/(Ln)$, must the conditional success probability fall strictly below $1/5$?
If this were true, the resulting expected decrease in $\log\sigma_t$ under \cref{eq:exact-log-step-drift} would substantially simplify our convergence analysis. This motivates the following conjecture.

\begin{conjecture}[Symmetric large-step contraction]
\label{conj:large-step-contraction}
Under \cref{ass:global-smoothness,ass:lower-bound}, there exist constants $p_+<1/5$ and $c>0$ such that whenever $\nabla f(x_t)\neq 0$ and $\sigma_t\ge c\|\nabla f(x_t)\|/(Ln)$,
\[
\mathbb P_t\{f(x_{t+1})<f(x_t)\}\le p_+<\frac{1}{5},
\]
and hence, by \cref{eq:exact-log-step-drift},
\[
\mathbb E_t[\log\sigma_{t+1}-\log\sigma_t]\le\eta\left(p_+-\frac{1}{5}\right)<0.
\]
\end{conjecture}

Indeed, prior convergence analyses of the adaptive $(1+1)$-ES~\cite{akimoto_drift_2018,glasmachers_global_2020,akimoto_global_2022,morinaga_convergence_2024} rely on an analogous large-step contraction mechanism. By assuming compact or bounded sublevel sets (for instance, through a compact initial sublevel set~\cite{glasmachers_global_2020} or stronger geometric structure such as sphere, positively homogeneous, or locally strongly convex objectives with ball-contained improving regions~\cite{akimoto_drift_2018,akimoto_global_2022,morinaga_convergence_2024}), one ensures that sufficiently large Gaussian mutations land outside the bounded improving region with high probability, yielding an upper bound $\mathbb P_t\{f(x_{t+1})<f(x_t)\}<1/5$ (and hence expected shrinkage $\mathbb E_t[\log\sigma_{t+1}-\log\sigma_t]<0$).

Under only \cref{ass:global-smoothness,ass:lower-bound}, however, \cref{conj:large-step-contraction} is \emph{false}: in general, no upper bound strictly below $1/5$ (or even strictly below $1$) exists, as illustrated by the following counterexample.

\begin{tcolorbox}[
  breakable,
  colback=black!2,
  colframe=black!45,
  boxrule=0.6pt,
  arc=2.5pt,
  left=8pt,right=8pt,top=6pt,bottom=6pt
]
  \begin{counterexample}
  \label{ex:large-step-nonshrinking}
  Revisit the one-dimensional objective $f_1(x)=e^{-x^2/2}$ from \cref{fig:example-f1}, which satisfies \cref{ass:global-smoothness,ass:lower-bound} with $L=\sup_{x\in\mathbb R}|(x^2-1)e^{-x^2/2}|=1$ and $f_*=0$. At the non-stationary point $x_t=1$ (where $|f_1'(1)|=e^{-1/2}>1/2$), a trial point $y_t=1+\sigma_t z_t$ strictly decreases $f_1$ if and only if $|1+\sigma_t z_t|>1$, i.e., $z_t>0$ or $z_t<-2/\sigma_t$. Since these two events are disjoint, denoting the standard normal cumulative distribution function by $\Phi$, we have
  \[
  \mathbb P_t\{f_1(x_{t+1})<f_1(x_t)\}
  =\mathbb P_t\{z_t>0\}+\mathbb P_t\left\{z_t<-\frac{2}{\sigma_t}\right\}
  =\frac{1}{2}+\Phi\left(-\frac{2}{\sigma_t}\right)
  \xrightarrow{\;\sigma_t\to\infty\;}1,
  \]
  and consequently, by \cref{eq:exact-log-step-drift},
  \[
  \mathbb E_t[\log\sigma_{t+1}-\log\sigma_t]
  =\eta\left(\frac{3}{10}+\Phi\left(-\frac{2}{\sigma_t}\right)\right)
  \xrightarrow{\;\sigma_t\to\infty\;}\frac{4}{5}\eta>0.
  \]
  Thus, for every $\sigma_t>0$ the success probability already exceeds $1/2$, while $\mathbb E_t[\log\sigma_{t+1}-\log\sigma_t]>\frac{3}{10}\eta>0$ grows toward $\frac{4}{5}\eta$ instead of turning negative. Hence \cref{conj:large-step-contraction} fails for every choice of $c>0$ and $p_+<1$ (in particular, for every $p_+<1/5$).
  \end{counterexample}
\end{tcolorbox}

\begin{remark}[Counterintuitive asymmetry of the $1/5$ rule]
\Cref{ex:large-step-nonshrinking} refutes \cref{conj:large-step-contraction} and exposes a fundamental asymmetry in the $1/5$ success rule. Whereas \cref{eq:general-success-probability,eq:exact-log-step-drift} guarantee expected step-size expansion for small step sizes (\cref{lem:small-step-success}), no symmetric contraction holds for large step sizes: even as $\sigma_t\to\infty$, the success probability can approach $1$, keeping \cref{eq:exact-log-step-drift} strictly positive. With only \cref{ass:global-smoothness,ass:lower-bound}, one cannot rely on \cref{eq:exact-log-step-drift} to contract large step sizes directly.
\end{remark}

\subsection{Descent Analysis via Gaussian Coupling}
\label{sec:large-step-coupling}

Because step-size dynamics alone cannot guarantee contraction in the large step-size regime ($\sigma_t\ge\sigma_\epsilon^+$), we shift our focus to the solution dynamics.
There are three mutually exclusive outcomes for the trial solution $y_t=x_t+\sigma_t z_t$:
\begin{enumerate}
\item \emph{Helpful failure} ($f(y_t)\ge f(x_t)$): although the mutation fails, it is a welcome failure that benefits the algorithm by shrinking $\sigma_t$ by $e^{-\eta/5}$ toward the intermediate regime.
\item \emph{Lucky hit} ($f(y_t)<f(x_t)$ and $\|\nabla f(y_t)\|<\epsilon$): a pleasant surprise---without relying on local gradient geometry near $x_t$, the large step happens to land on a distant improving point $x_{t+1}=y_t$ that is already $\epsilon$-stationary, immediately completing the task.
\item \emph{Troublesome success} ($f(y_t)<f(x_t)$ and $\|\nabla f(y_t)\|\ge\epsilon$): although the mutation succeeds in reducing $f$, it fails to reach an $\epsilon$-stationary point while expanding the already oversized step size $\sigma_t$ by $e^{4\eta/5}$.
\end{enumerate}
The first two outcomes are already favorable. We therefore focus on the third outcome---a troublesome success, which we denote by the event
\begin{equation}
\mathcal A_t:=\left\{f(y_t)<f(x_t),\ \|\nabla f(y_t)\|\ge\epsilon\right\}.
\label{eq:troublesome-success-event}
\end{equation}
Our goal here is to lower-bound the expected objective decrease when $\mathcal A_t$ occurs with nonnegligible probability.
The difficulty is that a large step may take $y_t$ far from $x_t$. In that case, the gradient at $y_t$ tells us little about the behavior of $f$ near $x_t$.
We propose to overcome this difficulty via a \emph{Gaussian coupling} argument with an additional \emph{auxiliary offspring}.
Specifically, given the actual offspring $y_t=x_t+\sigma_t z_t$, draw independently a new Gaussian vector $w\sim\mathcal N(0,I_n)$ and construct the auxiliary offspring $\widetilde y_t$ as
\begin{equation}
\widetilde y_t := \underbrace{x_t+\sqrt{\sigma_t^2-\delta^2} z_t}_{\widehat y_t}+\delta w,
\label{eq:auxiliary-offspring}
\end{equation}
where $\delta \in (0,\sigma_\epsilon^+)$ is a small constant, and $z_t$ is the same mutation vector used in generating $y_t$.
It is clear that $\widetilde y_t$ has the same distribution as $y_t$ conditioned on $\mathcal F_t$:
\[
\widetilde y_t \mid \mathcal F_t \overset{d}{=} y_t \mid \mathcal F_t \sim\mathcal N(x_t,\sigma_t^2 I_n).
\]
This allows us to recast the expected objective decrease in terms of $\widetilde y_t$, rather than $y_t$:
\begin{equation}
\mathbb E_t[f(x_t)-f(x_{t+1})]
=\mathbb E_t[(f(x_t)-f(y_t))_+]
=\mathbb E_t[(f(x_t)-f(\widetilde y_t))_+].
\label{eq:auxiliary-offspring-expected-decrease}
\end{equation}

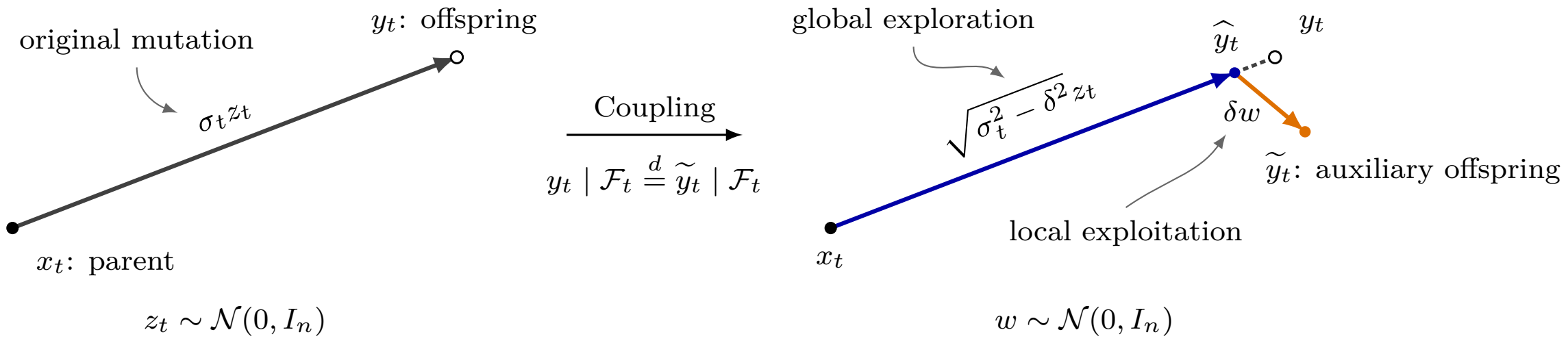
\begin{figure}[H]
\centering
\begin{tikzpicture}[>=latex,font=\footnotesize]
\node (original) at (1.80,2.35) {original mutation};
\draw[->,line width=1.15pt,black!75] (0.60,0.55) -- node[midway,above=1pt,sloped,text=black] (original-term) {$\sigma_t z_t$} (4.89,2.20);
\draw[->,thin,black!60] (original.south) to[out=-90,in=160] (original-term.north west);
\node[below right=3pt] at (0.60,0.55) {$x_t$: parent};
\draw[fill=black] (0.60,0.55) circle (1.5pt);
\node[above right=3pt] at (3.83,2.2) {$y_t$: offspring};
\draw[fill=white,line width=.55pt] (4.89,2.20) circle (1.65pt);
\node at (2.75,-0.35) {$z_t\sim\mathcal N(0,I_n)$};

\draw[->,semithick] (5.95,1.45) -- (7.65,1.45);
\node[above] at (6.80,1.45) {Coupling};
\node[below=1pt] at (6.80,1.45) {$y_t\mid\mathcal F_t\overset{d}{=}\widetilde y_t\mid\mathcal F_t$};

\node (exploration) at (9.30,2.55) {global exploration};
\node (exploitation) at (11.35,0.50) {local exploitation};
\draw[->,line width=1.15pt,blue!65!black] (8.5000,0.5500) -- node[midway,above=1pt,sloped,text=black] (exploration-term) {$\sqrt{\sigma_t^2-\delta^2} z_t$} (12.4000,2.0500);
\draw[->,thin,black!60] (exploration.south) to[out=-90,in=145] (exploration-term.north);
\draw[black!75,line width=1pt,dash pattern=on 1.5pt off 1pt] (12.4000,2.0500) -- (12.7900,2.2000);
\draw[->,line width=1.15pt,orange!87!black] (12.4000,2.0500) -- (13.0800,1.4800);
\node[right=3pt] (auxiliary) at (12.47,1.13) {$\widetilde y_t$: auxiliary offspring};
\node[below left] (exploitation-term) at (12.78,1.9) {$\delta w$};
\draw[->,thin,black!60] (exploitation.north) to[out=35,in=235] (exploitation-term);
\node[below=3pt] at (8.5000,0.5500) {$x_t$};
\draw[fill=black] (8.5000,0.5500) circle (1.5pt);
\draw[fill=blue!65!black,draw=blue!65!black] (12.4000,2.0500) circle (1.3pt);
\node[above=2pt,xshift=-2pt] at (12.4000,2.0500) {$\widehat y_t$};
\draw[fill=orange!87!black,draw=orange!87!black] (13.0800,1.4800) circle (1.35pt);
\node[above right=3pt] at (12.7900,2.2000) {$y_t$};
\draw[fill=white,line width=.55pt] (12.7900,2.2000) circle (1.65pt);
\node at (10.95,-0.35) {$w\sim\mathcal N(0,I_n)$};
\end{tikzpicture}
\caption{Gaussian coupling via the auxiliary offspring $\widetilde y_t=\widehat y_t+\delta w$ in \cref{eq:auxiliary-offspring}. Although $y_t$ (open circle) and $\widetilde y_t$ (orange dot, perturbed from the intermediate point $\widehat y_t$ marked by the blue dot) are distinct realizations, they share the same conditional distribution $\mathcal N(x_t,\sigma_t^2 I_n)$ given $\mathcal F_t$ and therefore yield the same expected objective decrease.}
\label{fig:mutation-decomposition}
\end{figure}

We now take a closer look at the construction of $\widetilde y_t$ in \cref{eq:auxiliary-offspring} and illustrate how it helps to analyze the expected objective decrease. 
As shown in \cref{fig:mutation-decomposition}, the auxiliary offspring $\widetilde y_t$ can be obtained from $x_t$ via a two-step transition: \[
x_t \xRightarrow[\text{global exploration step}]{+\sqrt{\sigma_t^2-\delta^2}z_t} \widehat y_t \xRightarrow[\text{local exploitation step}]{+\delta w} \widetilde y_t,
\]
where $\widehat y_t$ is introduced in \cref{eq:auxiliary-offspring} for convenience.
Since $\sigma_t$ is large while $\delta$ is relatively small, the first step discards the local information around $x_t$ and produces an intermediate point $\widehat y_t$ far from $x_t$. We therefore view this step as ``global exploration'', following the terminology in the evolutionary computation literature~\cite{crepinsek_exploration_2013}.
Moreover, since this step is along the shared mutation direction $z_t$, the intermediate point $\widehat y_t$ is close to the actual offspring $y_t$ and we expect it to preserve the latter's objective/gradient information, i.e.,
\begin{equation}\label{eq:approximation-effort-of-indetmediate-solution}
  f(\widehat y_t) \approx f(y_t), \quad \|\nabla f(\widehat y_t)\| \approx \|\nabla f(y_t)\|.
\end{equation}
The second step adds a small perturbation $\delta w$ to $\widehat y_t$, yielding the auxiliary offspring $\widetilde y_t$. Recall that $w$ is independently Gaussian distributed and $\delta \in (0,\sigma_\epsilon^+)$, so this step mimics exactly an independent mutation operation in the small or intermediate step-size regimes.
By \cref{eq:expected-objective-decrease-bound} of \cref{lem:one-step-objective-decrease}, this step yields a guaranteed expected decrease, so we call it a ``local exploitation'' step.
Combining the above two steps with \cref{eq:auxiliary-offspring-expected-decrease}, we can lower-bound the expected objective decrease $\mathbb E_t[(f(x_t)-f(y_t))_+]$ through the local decrease $(f(\widehat y_t)-f(\widetilde y_t))_+$. Whenever the approximation \cref{eq:approximation-effort-of-indetmediate-solution} holds accurately (for carefully chosen $\delta$, as will be detailed below), the discrepancy between $y_t$ and $\widehat y_t$ is well controlled, so the local decrease from $\widehat y_t$ to $\widetilde y_t$ translates into a net expected objective decrease.

We now formalize the two-step analysis of the Gaussian coupling: \cref{lem:large-step-local-decrease} establishes that the intermediate point $\widehat y_t$ approximates the gradient and objective value of $y_t$ with high probability, giving a quantitative verification of \cref{eq:approximation-effort-of-indetmediate-solution}. \Cref{lem:large-step-decrease} then combines this with local exploitation around $\widehat y_t$ to lower-bound the expected objective decrease.

\begin{lemma}[Approximation bounds for the intermediate point]
\label{lem:large-step-local-decrease}
Under \cref{ass:global-smoothness}, let $\epsilon>0$, suppose $\|\nabla f(x_t)\|\ge\epsilon$ and $\sigma_t\ge\sigma_\epsilon^+$, and set
\begin{equation}\label{eq:setting-of-delta}
  \delta := \frac{\epsilon}{256Ln} \overset{\cref{eq:step-size-thresholds}}= \frac{\sigma_\epsilon^+}{64}.
\end{equation}
Define $\mathcal B_t:=\mathcal B_{t,1}\cap\mathcal B_{t,2}$, where
\begin{equation}
\mathcal B_{t,1}:=\left\{|\langle\nabla f(x_t),z_t\rangle|\le\sqrt{20}\|\nabla f(x_t)\|\right\},
\qquad
\mathcal B_{t,2}:=\left\{\|z_t\|^2\le 20n\right\}.
\label{eq:typical-mutation-event}
\end{equation}
Then
\begin{equation}
\mathbb P_t\{\mathcal B_t\}\ge \frac{9}{10},
\label{eq:typical-event-probability}
\end{equation}
and whenever $\mathcal B_t$ occurs, the intermediate point $\widehat y_t$ in \cref{eq:auxiliary-offspring} satisfies
\begin{equation}
\|\nabla f(\widehat y_t)-\nabla f(y_t)\|\le \frac{\epsilon}{64},
\label{eq:intermediate-gradient-bound}
\end{equation}
and
\begin{equation}
\bigl(f(\widehat y_t)-f(y_t)\bigr)_+\le \frac{5}{64}\delta\|\nabla f(y_t)\|+\frac{41}{256}\delta\epsilon.
\label{eq:intermediate-objective-bound}
\end{equation}
\end{lemma}

The proof is given in \cref{app:large-step-local-proof}. 
\Cref{eq:intermediate-gradient-bound,eq:intermediate-objective-bound} bound the differences in gradients and objectives between $\widehat y_t$ and $y_t$.
The events $\mathcal B_{t,1}$ and $\mathcal B_{t,2}$ here are sufficient conditions for these bounds: $\mathcal B_{t,1}$ requires the projection of the mutation vector $z_t$ onto $\nabla f(x_t)$ to be bounded, while $\mathcal B_{t,2}$ precludes extremely long mutations.
Fortunately, as confirmed in \cref{eq:typical-event-probability}, both events occur with high probability (at least $9/10$). Thus, the bounds \cref{eq:intermediate-gradient-bound,eq:intermediate-objective-bound} hold with high probability and can be used directly in the subsequent analysis.

The implication of \cref{lem:large-step-local-decrease} becomes clear when the troublesome success $\mathcal A_t$ occurs together with $\mathcal B_t$.
In this case, \cref{eq:intermediate-gradient-bound} implies $\widehat y_t$ retains a large gradient, so the local exploitation step $\widetilde y_t=\widehat y_t+\delta w$ around $\widehat y_t$ yields enough expected decrease below $f(\widehat y_t)$ to strictly outweigh the bounded approximation error $(f(\widehat y_t)-f(y_t))_+$ in \cref{eq:intermediate-objective-bound}, leaving a net expected decrease below $f(y_t)<f(x_t)$.
This allows us to bound the per-iteration decrease in terms of $\mathbb{P}_t\{\mathcal A_t\}$, which we formalize below.

\begin{lemma}[Expected decrease for large step sizes]
\label{lem:large-step-decrease}
Under \cref{ass:global-smoothness}, for any $\epsilon>0$, if $\|\nabla f(x_t)\|\ge\epsilon$ and $\sigma_t\ge\sigma_\epsilon^+$, then
\begin{equation}
\mathbb E_t[f(x_t)-f(x_{t+1})]
\ge\frac{\epsilon^2}{2048Ln}
\left(\mathbb P_t\{\mathcal A_t\}-\frac{1}{10}\right)_+.
\label{eq:large-step-expected-decrease}
\end{equation}
\end{lemma}

The proof is given in \cref{app:large-step-decrease-proof}. \Cref{lem:large-step-decrease} resolves the large-step difficulty highlighted by \cref{ex:large-step-nonshrinking}: the lower bound \cref{eq:large-step-expected-decrease} does not deteriorate as $\sigma_t\to\infty$, and its threshold $1/10$ is strictly smaller than the target rate $1/5$ in \cref{eq:exact-log-step-drift}. Whenever a large step fails to contract $\log\sigma_t$ in expectation, \cref{eq:exact-log-step-drift} implies that the total success probability (the sum of the lucky-hit probability and $\mathbb P_t\{\mathcal A_t\}$) is at least $1/5$; thus, either a lucky hit occurs with nonnegligible probability or $\mathbb P_t\{\mathcal A_t\}$ strictly exceeds $1/10$, in which case \cref{eq:large-step-expected-decrease} guarantees a uniform expected objective decrease of order $\epsilon^2/(Ln)$.

\section{Main Convergence Theorem}
\label{sec:lyapunov-drift}

We now bring together the regime-wise estimates from \cref{sec:one-step-estimates,sec:three-regime-analysis} to establish our main convergence theorem (\cref{thm:almost-sure-gradient-liminf}).
To track the solution progress and step-size dynamics simultaneously across all three regimes, we construct a Lyapunov function that combines the objective gap $f(x_t)-f_*$, a logarithmic step-size penalty measuring deviation from a reference step size $\sigma_\epsilon^*$, and an indicator of whether the current iterate is $\epsilon$-stationary:
\begin{equation}
V_t:=\underbrace{f(x_t)-f_*}_{\text{objective gap}}
+\underbrace{\frac{10k_\epsilon}{\eta}\left|\log\frac{\sigma_t}{\sigma_\epsilon^*}\right|}_{\text{step-size deviation}}
+\underbrace{10k_\epsilon\,\mathbb I\{\|\nabla f(x_t)\|\ge\epsilon\}}_{\text{stationarity indicator}},
\label{eq:lyapunov-function}
\end{equation}
where $k_\epsilon>0$ is the penalty coefficient, and $\sigma_\epsilon^*$ is the reference step size.

\begin{figure}[H]
\centering
\begin{tikzpicture}[>=latex,font=\footnotesize]
\def\xLbl{2.10}   
\def\xStart{2.35} 
\def\xSm{5.70}    
\def\xStar{9.50}  
\def\xSp{11.10}   
\def\xEnd{14.40}  

\fill[teal!7] (\xSm,-1.12) rectangle (\xSp,3.62);

\foreach \x in {\xSm,\xSp} {
  \draw[densely dashed,black!22,thin] (\x,-1.12) -- (\x,3.62);
}
\draw[densely dotted,red!65!black,semithick] (\xStar,-1.12) -- (\xStar,3.62);

\node[anchor=east,align=right] at (\xLbl,2.85) {\textbf{Step-size}\\\textbf{regimes}};

\draw[<-,line width=2.5pt,blue!65!black] (2.45,3.00) -- (\xSm,3.00);
\draw[line width=2.5pt,teal!75!black] (\xSm,3.00) -- (\xSp,3.00);
\draw[->,line width=2.5pt,orange!80!black] (\xSp,3.00) -- (14.25,3.00);

\fill[blue!65!black] (\xSm,3.00) circle (2.3pt);
\fill[orange!80!black] (\xSp,3.00) circle (2.3pt);

\node[above=3pt,font=\scriptsize,blue!65!black,fill=white,fill opacity=0.85,text opacity=1,inner sep=1pt]
  at (4.08,3.00) {$\sigma_t\le\sigma_\epsilon^-$};
\node[above=3pt,font=\scriptsize,teal!75!black,fill=white,fill opacity=0.85,text opacity=1,inner sep=1pt]
  at (8.40,3.00) {$\sigma_\epsilon^-<\sigma_t<\sigma_\epsilon^+$};
\node[above=3pt,font=\scriptsize,orange!80!black,fill=white,fill opacity=0.85,text opacity=1,inner sep=1pt]
  at (12.68,3.00) {$\sigma_t\ge\sigma_\epsilon^+$};

\node[below=4pt,align=center,font=\scriptsize,blue!65!black,fill=white,fill opacity=0.85,text opacity=1,inner sep=1pt]
  at (4.08,3.00) {\textbf{Small} ({\hypersetup{hidelinks}\cref{lem:small-step-success}})\\$\mathbb P_t\{\text{succ.}\}\ge\frac{3}{10}\Rightarrow\log\sigma_t\uparrow$};

\node[below=4pt,align=center,font=\scriptsize,teal!75!black,fill=white,fill opacity=0.85,text opacity=1,inner sep=1pt]
  at (8.40,3.00) {\textbf{Intermediate} (contains $\sigma_\epsilon^*$)\\uniform $f\!\downarrow$ offsets penalty rise};

\node[below=4pt,align=center,font=\scriptsize,orange!80!black,fill=white,fill opacity=0.85,text opacity=1,inner sep=1pt]
  at (12.68,3.00) {\textbf{Large} ({\hypersetup{hidelinks}\cref{lem:large-step-decrease}})\\$\log\sigma_t\downarrow$, $f\!\downarrow$, or $\|\nabla f(y_t)\|<\epsilon$};

\draw[black!22,thin] (0.25,1.80) -- (\xEnd,1.80);

\node[anchor=east,align=right] at (\xLbl,0.62) {\textbf{Step-size}\\\textbf{penalty}\\$\frac{10k_\epsilon}{\eta}\bigl|\log\frac{\sigma}{\sigma_\epsilon^*}\bigr|$};
\draw[->,semithick,black!75] (\xStart,-0.20) -- (\xEnd,-0.20) node[right] {$\log\sigma$};

\draw[line width=1.3pt,black!85]
  (2.85,1.46) -- (\xStar,-0.20) -- (14.00,0.93);
\fill[red!70!black] (\xStar,-0.20) circle (2.4pt);

\foreach \x in {\xSm,\xStar,\xSp} {
  \draw[black!75] (\x,-0.26) -- (\x,-0.14);
}
\node[below=3pt,font=\scriptsize,fill=white,fill opacity=0.85,text opacity=1,inner sep=1pt]
  at (\xSm,-0.24) {$\log\sigma_\epsilon^-$};
\node[below=3pt,align=center,font=\scriptsize,black,fill=white,fill opacity=0.85,text opacity=1,inner sep=1pt]
  at (\xStar,-0.24) {$\log\sigma_\epsilon^*$\\[-1pt]{\tiny(reference)}};
\node[below=3pt,font=\scriptsize,fill=white,fill opacity=0.85,text opacity=1,inner sep=1pt]
  at (\xSp,-0.24) {$\log\sigma_\epsilon^+$};
\end{tikzpicture}
\caption{Unified step-size regimes and step-size penalty on the $\log\sigma$ axis when $\|\nabla f(x_t)\|\ge\epsilon$. Top: the three step-size regimes (small, intermediate, and large) defined by $\sigma_\epsilon^-=\frac{\epsilon e^{-\eta}}{16Ln}$ and $\sigma_\epsilon^+=\frac{\epsilon}{4Ln}$ in \cref{eq:step-size-thresholds,eq:step-size-regimes}. Bottom: the V-shaped logarithmic step-size penalty $\frac{10k_\epsilon}{\eta}\bigl|\log(\sigma/\sigma_\epsilon^*)\bigr|$ in \cref{eq:lyapunov-function} with vertex at the reference step size $\log\sigma_\epsilon^*=\log\sigma_\epsilon^+-\eta/5\in(\log\sigma_\epsilon^-,\log\sigma_\epsilon^+)$.}
\label{fig:step-size-regimes}
\end{figure}
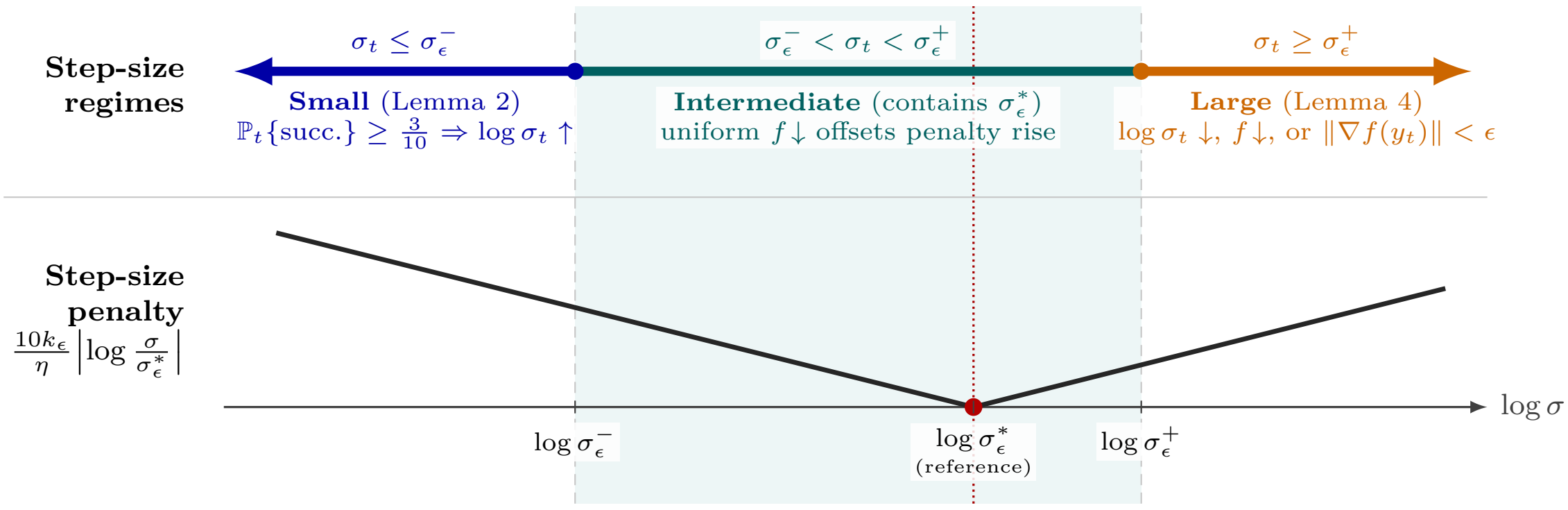

We specify the reference step size as
\begin{equation}
\sigma_\epsilon^*:=\sigma_\epsilon^+ e^{-\eta/5}=\frac{\epsilon e^{-\eta/5}}{4Ln}.
\label{eq:reference-step-size}
\end{equation}
Adopting this setting has two technical benefits:
(i) it lies strictly inside the interval $(\sigma_\epsilon^-,\sigma_\epsilon^+)$ as guaranteed by \cref{eq:threshold-separation}; and (ii) it ensures that $\sigma_t\ge\sigma_\epsilon^+$ implies $\sigma_{t+1}\ge\sigma_\epsilon^*$ (and similarly $\sigma_t\le\sigma_\epsilon^-$ implies $\sigma_{t+1}<\sigma_\epsilon^*$), so one-step updates never cross the reference step size $\sigma_\epsilon^*$ outside the intermediate regime.
The dynamics of the penalty over different step-size regimes are illustrated in \cref{fig:step-size-regimes}.

The coefficient $k_\epsilon$ in \cref{eq:lyapunov-function} balances the objective gap, the step-size penalty, and the stationarity indicator, aligning the distinct solution and step-size dynamics across the three step-size regimes of \cref{eq:step-size-regimes}.
A carefully chosen $k_\epsilon$ admits a uniform lower bound on the expected per-iteration decrease of the Lyapunov function.
We detail this in the following lemma, which is the key technical result of our analysis.

\begin{lemma}[Uniform expected decrease]
\label{lem:conditional-lyapunov-drift}
Set
\begin{equation}
C_\eta:=\max\{576e^\eta,20480\},\qquad
k_\epsilon:=\frac{\epsilon^2}{C_\eta Ln}.
\label{eq:uniform-drift-constant}
\end{equation}
Under \cref{ass:global-smoothness,ass:lower-bound}, if $\|\nabla f(x_t)\|\ge\epsilon$, then
\begin{equation}
\mathbb E_t[V_{t+1}-V_t]
\le -k_\epsilon.
\label{eq:conditional-lyapunov-drift}
\end{equation}
\end{lemma}

The proof is given in \cref{app:conditional-drift-proof}. 
The key implication is that, as long as $\|\nabla f(x_t)\| \ge \epsilon$, the expected per-iteration decrease in $V_t$ is uniformly bounded below by $k_\epsilon$. Since $V_t$ is nonnegative, such a uniform decrease in expectation cannot persist indefinitely.
This provides the basis for bounding the expected time to reach an $\epsilon$-stationary point.

\begin{theorem}[First-order convergence and expected iteration complexity]
\label{thm:almost-sure-gradient-liminf}
Under \cref{ass:global-smoothness,ass:lower-bound}, for any $x_0$, any $\sigma_0>0$, and any fixed $\eta>0$, the sequence generated by \crefrange{eq:gaussian-trial-point}{eq:step-size-update} satisfies
\begin{equation}
\mathbb P\left\{\liminf_{t\to\infty}\|\nabla f(x_t)\|=0\right\}=1.
\label{eq:almost-sure-gradient-liminf}
\end{equation}
For each tolerance $\epsilon>0$, the first hitting time of the set of $\epsilon$-stationary points is bounded in expectation by
\begin{equation}
\mathbb E[\tau_\epsilon]\le C_\eta\frac{nL\Delta_0}{\epsilon^2}
+\frac{10}{\eta}\left|\log\frac{4Ln\sigma_0}{\epsilon}\right|+12,
\label{eq:expected-iteration-complexity}
\end{equation}
where $\Delta_0=f(x_0)-f_*$ and $C_\eta$ is defined in \cref{eq:uniform-drift-constant}.
\end{theorem}

\textbf{Proof sketch of \cref{thm:almost-sure-gradient-liminf}.}
\Cref{thm:almost-sure-gradient-liminf} follows from \cref{lem:conditional-lyapunov-drift} by tracking a running upper estimate of the hitting time $\tau_\epsilon$:
\begin{equation}
M_t := \underbrace{\min\{t,\,\tau_\epsilon\}}_{\text{elapsed steps}}
+ \underbrace{\frac{1}{k_\epsilon}V_{\min\{t,\,\tau_\epsilon\}}}_{\text{estimated remaining steps}}.
\label{eq:stopped-estimator}
\end{equation}
At iteration $t$, the first term records the steps already spent before reaching an $\epsilon$-stationary point, while the second term divides the remaining Lyapunov value by the guaranteed expected per-step decrease $k_\epsilon$ from \cref{lem:conditional-lyapunov-drift} to conservatively estimate the remaining steps. Before termination, each step adds $1$ to the first term while \cref{eq:conditional-lyapunov-drift} reduces the second term in expectation by at least $1$; once $\tau_\epsilon$ is reached, $M_t$ freezes. Thus $\{M_t\}_{t\ge 0}$ is a nonnegative supermartingale, from which the expected iteration complexity \cref{eq:expected-iteration-complexity} follows immediately by the supermartingale property and monotone convergence (yielding $\mathbb E[\tau_\epsilon]\le M_0=\frac{1}{k_\epsilon}V_0$), and restarting this hitting-time bound from every deterministic time yields the almost-sure convergence \cref{eq:almost-sure-gradient-liminf}. For completeness, the full proof of \cref{thm:almost-sure-gradient-liminf} is presented in \cref{app:thm1-proof}.

\begin{remark}[Significance of the asymptotic guarantee]
By \cref{eq:almost-sure-gradient-liminf}, a single run achieves subsequential first-order stationarity almost surely: there exists a random subsequence $\{x_{t_k}\}$ along which $\|\nabla f(x_{t_k})\|\to 0$.
Crucially, this global guarantee holds from any initial point $x_0$, any initial step size $\sigma_0>0$, and any fixed adaptation rate $\eta>0$, without requiring bounded iterates or tuning $\eta$ to the smoothness parameter $L$.
\end{remark}

\begin{remark}[Complexity scaling and comparison]
For fixed initialization and $\eta>0$, \cref{eq:expected-iteration-complexity} yields
\[
  \mathbb E[\tau_\epsilon]
  =O\!\left(\frac{nL\Delta_0}{\epsilon^2}\right)
  \qquad\text{as }\epsilon\downarrow 0,
\]
while the initial step size enters only logarithmically via $\frac{10}{\eta}\bigl|\log\frac{4Ln\sigma_0}{\epsilon}\bigr|$.
This leading $O(nL\Delta_0/\epsilon^2)$ scaling matches the best-known iteration complexity of zeroth-order methods on $L$-smooth nonconvex functions~\cite{nesterov_random_2017,bergou_stochastic_2020}, while \cref{alg:one-fifth-es} relies solely on comparison-based adaptive step-size control without knowing $L$ or $\epsilon$.
In particular, the $O(L\Delta_0/\epsilon^2)$ dependence on smoothness, initial gap, and accuracy matches that of deterministic gradient descent on smooth nonconvex functions~\cite{nesterov_introductory_2004}, and the linear factor $n$ reflects the standard dimension overhead of isotropic zeroth-order exploration in $\mathbb R^n$.
\end{remark}

\section{\texorpdfstring{Extension: Linear Convergence under the Polyak--\L{}ojasiewicz Condition}{Extension: Linear Convergence under the Polyak-Lojasiewicz Condition}}
\label{sec:pl-linear-convergence}

When the objective additionally satisfies the Polyak--\L{}ojasiewicz (PL) inequality~\cite{karimi_linear_2016}, the same $(1+1)$-ES with the $1/5$ success rule attains a linear rate in the sense that the expected number of iterations to reach an objective gap below $\epsilon$ grows at most logarithmically in $1/\epsilon$. The algorithm requires neither restarts nor knowledge of $L$ or $\mu$.

\begin{assumption}[Polyak--\L{}ojasiewicz condition]
\label{ass:pl-condition}
There exists $\mu>0$ such that for all $x\in\mathbb R^n$,
\begin{equation}
\frac{1}{2}\|\nabla f(x)\|^2 \ge \mu\bigl(f(x)-f_*\bigr).
\label{eq:pl-condition}
\end{equation}
\end{assumption}

\Cref{ass:pl-condition} is strictly weaker than strong convexity and allows nonconvex landscapes with non-isolated global minimizers, while ensuring that every stationary point is globally optimal~\cite{karimi_linear_2016}.

\begin{remark}[Large-step difficulty under the PL condition]
Unlike strongly convex smooth functions (for which linear convergence of the $(1+1)$-ES has already been established via bounded-sublevel-set analyses~\cite{morinaga_generalized_2019,akimoto_global_2022,morinaga_convergence_2024}), a smooth PL function can have unbounded sublevel sets on which large-step contraction fails.
For instance, revisiting $f_2(x)=\tfrac12(\max\{x,0\})^2$ from \cref{fig:example-f2}, we see that $f_2$ satisfies \crefrange{ass:global-smoothness}{ass:pl-condition} with $L=\mu=1$, yet at $x_t=1$ its success probability equals $1/2>1/5$ for every $\sigma_t>0$.
Thus \cref{conj:large-step-contraction} fails even under the PL condition, so prior bounded-sublevel-set techniques (such as those in~\cite{morinaga_generalized_2019,akimoto_global_2022,morinaga_convergence_2024}) cannot be directly applied and our Gaussian coupling framework remains essential.
\end{remark}

To quantify global convergence under \cref{ass:pl-condition}, we measure progress by the optimality gap $f(x_t)-f_*$ and define, for $\epsilon>0$, the \emph{function-value first hitting time}
\begin{equation}
\tau_\epsilon^f:=\inf\{t\ge 0: f(x_t)-f_*<\epsilon\}
\quad(\inf\varnothing:=+\infty).
\label{eq:function-value-hitting-time}
\end{equation}
The following theorem establishes almost-sure convergence of $f(x_t)$ to $f_*$ and a logarithmic expected hitting-time bound on $\tau_\epsilon^f$.

\begin{theorem}[Linear convergence under the PL condition]
\label{thm:pl-linear-convergence}
Under \cref{ass:global-smoothness,ass:lower-bound,ass:pl-condition}, for any $x_0\in\mathbb R^n$, any $\sigma_0>0$, and any fixed $\eta>0$, the sequence generated by \crefrange{eq:gaussian-trial-point}{eq:step-size-update} satisfies
\begin{equation}
\mathbb P\left\{\lim_{t\to\infty}f(x_t)=f_*\right\}=1.
\label{eq:pl-almost-sure-convergence}
\end{equation}
Moreover, for any tolerance $\epsilon\in(0,\,\Delta_0]$, with $C_\eta$ as in \cref{eq:uniform-drift-constant}, the expected hitting time \cref{eq:function-value-hitting-time} satisfies
\begin{equation}
\mathbb E[\tau_\epsilon^f]
\le\left(C_\eta\frac{nL}{\mu}+\frac{5}{\eta}+20\right)\left(\log\frac{\Delta_0}{\epsilon}+1\right)
+\frac{10}{\eta}\left|\log\frac{4Ln\sigma_0}{\sqrt{\mu\Delta_0}}\right|+2.
\label{eq:pl-expected-complexity}
\end{equation}
\end{theorem}

\textbf{Proof sketch of \cref{thm:pl-linear-convergence}.}
The proof applies \cref{lem:conditional-lyapunov-drift} at the gap-dependent gradient tolerance $\epsilon_t=\sqrt{\mu(f(x_t)-f_*)}$. By \cref{eq:pl-condition}, hitting this tolerance in one step reduces the objective gap by at least half, allowing us to bound $\mathbb E[\tau_\epsilon^f]$ by summing the relative objective decreases and the changes in the step-size penalty. The full proof is given in \cref{app:pl-proof}.

\begin{remark}[Complexity scaling]
For fixed initialization ($\Delta_0>0$) and $\eta>0$, \cref{eq:pl-expected-complexity} yields
\[
\mathbb E[\tau_\epsilon^f]
=O\!\left(\left(\frac{nL}{\mu}+\frac{1}{\eta}\right)\log\frac{\Delta_0}{\epsilon}\right)
\qquad\text{as }\epsilon\downarrow 0,
\]
while the initial step size $\sigma_0$ enters only logarithmically via $\frac{10}{\eta}\bigl|\log\frac{4Ln\sigma_0}{\sqrt{\mu\Delta_0}}\bigr|$.
The linear dimension dependence $O(n)$ and logarithmic accuracy dependence $O(\log(1/\epsilon))$ match the $\Omega(n\log(1/\epsilon))$ expected-runtime lower bound for the isotropic $(1+1)$-ES on the sphere function~\cite[Theorem~14]{jagerskupper_algorithmic_2007} (which is $1$-smooth and $1$-PL).
Moreover, the $O((nL/\mu)\log(1/\epsilon))$ scaling with respect to the condition number $L/\mu$ matches the best-known complexity of zeroth-order methods on smooth strongly convex and PL functions~\cite{nesterov_random_2017,bergou_stochastic_2020}, as well as the corresponding $\exp(-\Omega(\mu/(nL)))$ per-iteration linear convergence rate of the $(1+1)$-ES on locally strongly convex landscapes~\cite{morinaga_convergence_2024}.
\end{remark}

\section{Conclusion}
\label{sec:conclusion}

We established global first-order convergence and nonasymptotic iteration complexity for the $(1+1)$-ES with the $1/5$ success rule under only global smoothness and lower boundedness, removing the compactness and geometric restrictions on sublevel sets required by prior analyses.
To overcome the breakdown of large-step contraction on unbounded sublevel sets, we introduced a Gaussian coupling estimate together with a Lyapunov function combining the objective gap, the logarithmic step-size deviation, and a first-order stationarity indicator.
This framework yields almost-sure subsequential first-order stationarity with an expected iteration complexity matching the best-known zeroth-order rate up to a logarithmic initial step-size term, and extends directly to linear convergence in expected hitting time under the Polyak--\L{}ojasiewicz condition.

\appendix

\section{\texorpdfstring{Proof of \cref{lem:one-step-objective-decrease}}{Proof of Lemma 1}}
\label{app:one-step-proof}

Throughout the appendices, we repeatedly use the standard descent lemma implied by \cref{ass:global-smoothness}: for all $x,h\in\mathbb R^n$,
\begin{equation}
f(x+h)\le f(x)+\langle\nabla f(x),h\rangle+\frac L2\|h\|^2.
\label{eq:smoothness-upper-bound}
\end{equation}

\begin{proof}
By the elitist update rule, the objective decrease is the positive part of $f(x_t)-f(y_t)$:
\[
\begin{aligned}
f(x_t)-f(x_{t+1})
&=\left(f(x_t)-f(y_t)\right)_+\\
&\overset{\cref{eq:smoothness-upper-bound}}{\ge}
\left(-\sigma_t\langle\nabla f(x_t),z_t\rangle
          -\frac L2\sigma_t^2\|z_t\|^2\right)_+\\
&\ge\left(-\sigma_t\langle\nabla f(x_t),z_t\rangle\right)_+
          -\frac L2\sigma_t^2\|z_t\|^2,
\end{aligned}
\]
where the last step uses $(a-b)_+\ge(a)_+-b$ for $b\ge0$.
Given $\mathcal F_t$, the projection $\langle\nabla f(x_t),z_t\rangle$ is centered Gaussian with variance $\|\nabla f(x_t)\|^2$. Thus
\begin{equation}
\mathbb E_t[(-\langle\nabla f(x_t),z_t\rangle)_+]
=\frac{\|\nabla f(x_t)\|}{\sqrt{2\pi}}\int_0^\infty s e^{-s^2/2}\,\mathrm{d}s
=\frac{\|\nabla f(x_t)\|}{\sqrt{2\pi}}
\ge\frac{3}{8}\|\nabla f(x_t)\|.
\label{eq:gaussian-projection-negative-part}
\end{equation}
Taking conditional expectations in the bound on $f(x_t)-f(x_{t+1})$ and using $\mathbb E_t[\|z_t\|^2]=n$ together with \cref{eq:gaussian-projection-negative-part} gives $\mathbb E_t[f(x_t)-f(x_{t+1})]\ge\frac{3}{8}\sigma_t\|\nabla f(x_t)\|-\frac{Ln}{2}\sigma_t^2$, which factors into \cref{eq:expected-objective-decrease-bound}.

Next, \cref{eq:general-success-probability} holds trivially when $\|\nabla f(x_t)\|=0$ (with the convention $1/0=+\infty$), so suppose $\|\nabla f(x_t)\|>0$.
To bound the success probability from below, let 
\[
  Z:=-\left\langle \frac{\nabla f(x_t)}{\|\nabla f(x_t)\|},z_t\right\rangle.
\]
Then we have
\[
\begin{aligned}
\mathbb P_t\{f(x_{t+1})<f(x_t)\}
&\overset{\cref{eq:position-and-step-size-update}}=\mathbb P_t\{f(y_t)-f(x_t)<0\}\\
&\overset{\cref{eq:smoothness-upper-bound}}\ge
\mathbb P_t\left\{\sigma_t\langle\nabla f(x_t),z_t\rangle+\frac L2\sigma_t^2\|z_t\|^2<0\right\}\\
&=\mathbb P_t\left\{Z>\frac{L\sigma_t\|z_t\|^2}{2\|\nabla f(x_t)\|}\right\}.
\end{aligned}
\]
For any $M>0$, restricting the last event to $\|z_t\|^2\le Mn$ gives
\[
\begin{aligned}
\mathbb P_t\left\{Z>\frac{L\sigma_t\|z_t\|^2}{2\|\nabla f(x_t)\|}\right\}
&\ge\mathbb P_t\left\{Z>\frac{MLn\sigma_t}{2\|\nabla f(x_t)\|},\ \|z_t\|^2\le Mn\right\}\\
&\ge\mathbb P_t\left\{Z>\frac{MLn\sigma_t}{2\|\nabla f(x_t)\|}\right\}
-\mathbb P_t\{Z>0,\ \|z_t\|^2>Mn\}\\
&=\mathbb P_t\left\{Z>\frac{MLn\sigma_t}{2\|\nabla f(x_t)\|}\right\}
-\frac12\mathbb P_t\{\|z_t\|^2>Mn\},
\end{aligned}
\]
where the last equality follows from the symmetry of $z_t$.
Since $Z$ is standard normal given $\mathcal F_t$, for any $u>0$ we have
\[
\mathbb P_t\{Z>u\}
=\frac12-\frac1{\sqrt{2\pi}}\int_0^u e^{-s^2/2}\,\mathrm ds
\ge\frac12-\frac u2.
\]
Taking $u=MLn\sigma_t/(2\|\nabla f(x_t)\|)$ and applying Markov's inequality $\mathbb P_t\{\|z_t\|^2>Mn\}\le\mathbb E_t[\|z_t\|^2]/(Mn)=1/M$ yields
\[
\mathbb P_t\{f(x_{t+1})<f(x_t)\}
\ge\frac12-\frac{MLn\sigma_t}{4\|\nabla f(x_t)\|}-\frac1{2M}.
\]
Setting $M=\sqrt{2\|\nabla f(x_t)\|/(Ln\sigma_t)}$ maximizes the lower bound and yields \cref{eq:general-success-probability}.

Taking logarithms on both sides of \cref{eq:step-size-update} and then taking conditional expectations gives \cref{eq:exact-log-step-drift}, since the solution update accepts the offspring exactly when $f(x_{t+1})<f(x_t)$.
\end{proof}

\section{\texorpdfstring{Proof of \cref{lem:small-step-success}}{Proof of Lemma 2}}
\label{app:small-step-proof}

\begin{proof}
Since $\|\nabla f(x_t)\|\ge\epsilon>0$ and $\sigma_t\le\sigma_\epsilon^-=\frac{\epsilon e^{-\eta}}{16Ln}$, applying \cref{eq:general-success-probability} gives
\[
\mathbb P_t\{f(x_{t+1})<f(x_t)\}
\ge\frac12-\sqrt{\frac{Ln\sigma_t}{2\|\nabla f(x_t)\|}}
\ge\frac12-\sqrt{\frac{e^{-\eta}}{32}}
\ge\frac12-\frac{1}{4\sqrt2}>\frac3{10},
\]
which proves \cref{eq:small-step-success-probability}. Substituting this lower bound into \cref{eq:exact-log-step-drift} gives
\[
\mathbb E_t[\log\sigma_{t+1}-\log\sigma_t]
\ge\eta\left(\frac3{10}-\frac15\right)=\frac{\eta}{10},
\]
establishing \cref{eq:small-step-log-step-drift}.
\end{proof}

\section{\texorpdfstring{Proof of \cref{lem:large-step-local-decrease}}{Proof of Lemma 3}}
\label{app:large-step-local-proof}

\begin{proof}

\textbf{The bound on $\mathbb{P}_t\{\mathcal B_t\}$.}

Writing $\bar E$ for the complement of an event $E$, we have $\bar{\mathcal B}_t=\bar{\mathcal B}_{t,1}\cup\bar{\mathcal B}_{t,2}$. Given $\mathcal F_t$, we have $z_t\sim\mathcal N(0,I_n)$ and $\|\nabla f(x_t)\|\ge\epsilon>0$, whence $\mathbb E_t[\langle\nabla f(x_t),z_t\rangle^2]=\|\nabla f(x_t)\|^2$ and $\mathbb E_t[\|z_t\|^2]=n$. Applying Markov's inequality to $\langle\nabla f(x_t),z_t\rangle^2$ and to $\|z_t\|^2$ gives
\[
\mathbb P_t\{\bar{\mathcal B}_{t,1}\}
=\mathbb P_t\left\{\langle\nabla f(x_t),z_t\rangle^2>20\|\nabla f(x_t)\|^2\right\}
\le\frac{\mathbb E_t[\langle\nabla f(x_t),z_t\rangle^2]}{20\|\nabla f(x_t)\|^2}
=\frac{1}{20},
\]
and
\[
\mathbb P_t\{\bar{\mathcal B}_{t,2}\}
=\mathbb P_t\{\|z_t\|^2>20n\}
\le\frac{\mathbb E_t[\|z_t\|^2]}{20n}
=\frac{1}{20}.
\]
By the union bound, $\mathbb P_t\{\bar{\mathcal B}_t\}\le\mathbb P_t\{\bar{\mathcal B}_{t,1}\}+\mathbb P_t\{\bar{\mathcal B}_{t,2}\}\le\frac{1}{10}$, so $\mathbb P_t\{\mathcal B_t\}=1-\mathbb P_t\{\bar{\mathcal B}_t\}\ge\frac{9}{10}$, proving \cref{eq:typical-event-probability}.

\textbf{The bound in \cref{eq:intermediate-gradient-bound}.}

First notice that there exists a trivial bound on the difference between the original step size $\sigma_t$ and the corresponding shrunken one used in constructing the coupled global exploration step $\sqrt{\sigma_t^2 - \delta^2}$:
\begin{equation} \label{eq:bounds-of-the-global-exploration-step}
  0 < \sigma_t - \sqrt{\sigma_t^2 - \delta^2} = \frac{\delta^2}{\sigma_t + \sqrt{\sigma_t^2 - \delta^2}} \le \frac{\delta^2}{\sigma_t}.
\end{equation}
Moreover, in the large step-size regime $\sigma_t \ge \sigma_\epsilon^+$, the right-hand side of the above is further bounded by
\begin{equation}\label{eq:72485}
\frac{\delta^2}{\sigma_t} \le \frac{\delta^2}{\sigma_\epsilon^+} \overset{\cref{eq:setting-of-delta}}= \frac{\delta}{64}.
\end{equation}
By the construction of $y_t$ and $\widehat y_t$, we bound $\|\widehat y_t - y_t\|$ as
\begin{equation}\label{eq:14808}
\|\widehat y_t - y_t\| \overset{(\ref{eq:gaussian-trial-point},\ref{eq:auxiliary-offspring})}= \left( \sigma_t - \sqrt{\sigma_t^2 - \delta^2}  \right)\|z_t\| 
\overset{\cref{eq:bounds-of-the-global-exploration-step}}\le  \frac{\delta^2}{\sigma_t} \|z_t\| 
\overset{\cref{eq:72485}} \le  \frac{\delta}{64} \|z_t\|.
\end{equation}

Suppose now that $\mathcal B_t=\mathcal B_{t,1}\cap\mathcal B_{t,2}$ occurs, so $|\langle\nabla f(x_t),z_t\rangle|\le\sqrt{20}\|\nabla f(x_t)\|$ and $\|z_t\|^2\le 20n$. 
We immediately reach the gradient bound \cref{eq:intermediate-gradient-bound} as
\[
\|\nabla f(\widehat y_t)-\nabla f(y_t)\|
\overset{\cref{eq:lipschitz-gradient}}{\le} L\|\widehat y_t-y_t\|
\overset{\cref{eq:14808}}{\le} \frac{L\delta}{64}\|z_t\|
\le \frac{L\delta}{64}\sqrt{20n}
\overset{\cref{eq:setting-of-delta}}{=}\frac{\sqrt{20}}{256\sqrt{n}}\cdot\frac{\epsilon}{64}
\le \frac{\epsilon}{64}.
\]

\textbf{The bound in \cref{eq:intermediate-objective-bound}.}

Applying \cref{eq:smoothness-upper-bound} at $y_t$ with displacement $\widehat y_t-y_t$ yields
\begin{equation}\label{eq:intermediate-objective-expansion}
f(\widehat y_t)-f(y_t)
\le |\langle\nabla f(y_t),\widehat y_t-y_t\rangle| + \frac{L}{2}\|\widehat y_t-y_t\|^2.
\end{equation}
In a similar way to \cref{eq:14808}, we bound the inner-product term $|\langle \nabla f(y_t),  \widehat y_t - y_t\rangle|$ in \cref{eq:intermediate-objective-expansion} as
\begin{equation*}
  \begin{split}
|\langle \nabla f(y_t),  \widehat y_t - y_t\rangle| 
& \overset{(\ref{eq:gaussian-trial-point},\ref{eq:auxiliary-offspring})}= \left( \sigma_t - \sqrt{\sigma_t^2 - \delta^2}  \right)|\langle\nabla f(y_t),z_t \rangle|  \\
& \overset{\cref{eq:bounds-of-the-global-exploration-step}}\le \frac{\delta^2}{\sigma_t} |\langle\nabla f(y_t),z_t \rangle| \\
& \le \frac{\delta^2}{\sigma_t} |\langle\nabla f(x_t),z_t \rangle| + \frac{\delta^2}{\sigma_t} \|\nabla f(x_t) - \nabla f(y_t)\|\|z_t\|\\
& \overset{\cref{eq:lipschitz-gradient}}\le \frac{\delta^2}{\sigma_t} |\langle\nabla f(x_t),z_t \rangle| + \frac{\delta^2}{\sigma_t} L \|x_t - y_t\|\|z_t\|\\
& \overset{\cref{eq:gaussian-trial-point}}= \frac{\delta^2}{\sigma_t} |\langle\nabla f(x_t),z_t \rangle| + L\delta^2 \|z_t\|^2 \\
& \overset{\mathcal B_{t,1}}\le \sqrt{20} \frac{\delta^2}{\sigma_t}\|\nabla f(x_t)\| + L\delta^2 \|z_t\|^2 \\
& \le \sqrt{20} \frac{\delta^2}{\sigma_t}(\|\nabla f(y_t)\| + \|\nabla f(x_t) - \nabla f(y_t)\|) + L\delta^2 \|z_t\|^2 \\
& \overset{\cref{eq:lipschitz-gradient}}\le \sqrt{20} \frac{\delta^2}{\sigma_t}(\|\nabla f(y_t)\| + L\|x_t - y_t\|) + L\delta^2 \|z_t\|^2 \\
& \overset{\cref{eq:gaussian-trial-point}}= \sqrt{20} \frac{\delta^2}{\sigma_t}(\|\nabla f(y_t)\| + L\sigma_t \|z_t\|) + L\delta^2 \|z_t\|^2 \\
& \overset{\cref{eq:72485}}{\le}  \frac{\sqrt{20}}{64}\delta\|\nabla f(y_t)\| + \sqrt{20}L\delta^2 \|z_t\| + L\delta^2 \|z_t\|^2 \\
& \overset{\mathcal B_{t,2}} \le   \frac{\sqrt{20}}{64}\delta\|\nabla f(y_t)\| + 20L\sqrt n\,\delta^2 + 20Ln\delta^2 \\
& \le   \frac{5}{64}\delta\|\nabla f(y_t)\| + 40Ln\delta^2.
  \end{split} 
\end{equation*}
Plugging the above together with  \cref{eq:14808} into \cref{eq:intermediate-objective-expansion} gives
\[
\begin{split}
f(\widehat y_t)-f(y_t)
& \le \frac{5}{64}\delta\|\nabla f(y_t)\| + 40Ln\delta^2 + \frac{L}{2} \frac{\delta^2}{64^2}\|z_t\|^2 \\
& \overset{\mathcal B_{t,2}}\le \frac{5}{64}\delta\|\nabla f(y_t)\| + 41Ln\delta^2 \\
&\overset{\cref{eq:setting-of-delta}}{=} \frac{5}{64}\delta\|\nabla f(y_t)\| + \frac{41}{256}\delta\epsilon.
\end{split}
\]
Since the right-hand side is nonnegative, taking $(\cdot)_+$ establishes \cref{eq:intermediate-objective-bound}.
\end{proof}

\section{\texorpdfstring{Proof of \cref{lem:large-step-decrease}}{Proof of Lemma 4}}
\label{app:large-step-decrease-proof}

\begin{proof}
To prove \cref{eq:large-step-expected-decrease}, we restrict the expected decrease in \cref{eq:auxiliary-offspring-expected-decrease} to $\mathcal A_t\cap\mathcal B_t$. Since this event is determined by $(\mathcal F_t,z_t)$, the tower property gives
\begin{equation}
\begin{split}
\mathbb E_t[f(x_t)-f(x_{t+1})]
&\overset{\cref{eq:auxiliary-offspring-expected-decrease}}{=} \mathbb E_t\bigl[(f(x_t)-f(\widetilde y_t))_+\bigr] \\
&\ge \mathbb E_t\bigl[(f(x_t)-f(\widetilde y_t))_+\,\mathbb I\{\mathcal A_t\cap\mathcal B_t\}\bigr] \\
&=\mathbb E_t\left[\mathbb I\{\mathcal A_t\cap\mathcal B_t\}
\,\mathbb E_t\bigl[(f(x_t)-f(\widetilde y_t))_+\mid z_t\bigr]\right].
\end{split}
\label{eq:large-step-tower-reduction}
\end{equation}
We therefore bound the inner conditional expectation on $\mathcal A_t\cap\mathcal B_t$.

Whenever $\mathcal A_t$ in \cref{eq:troublesome-success-event} occurs, we have $f(x_t)>f(y_t)$, and therefore
\begin{equation}
\begin{split}
(f(x_t)-f(\widetilde y_t))_+
&\ge (f(y_t)-f(\widetilde y_t))_+\\
&= \bigl((f(\widehat y_t)-f(\widetilde y_t))-(f(\widehat y_t)-f(y_t))\bigr)_+\\
&\ge (f(\widehat y_t)-f(\widetilde y_t))_+ - (f(\widehat y_t)-f(y_t))_+,
\end{split}
\label{eq:coupled-decrease-decomposition}
\end{equation}
where the last inequality uses $(a-b)_+\ge(a)_+-(b)_+$ for all $a,b\in\mathbb R$. For the local exploitation step $\widetilde y_t=\widehat y_t+\delta w$ from \cref{eq:auxiliary-offspring}, proceeding in a similar way to the proof of \cref{eq:expected-objective-decrease-bound} in \cref{app:one-step-proof}, we apply \cref{eq:smoothness-upper-bound} at $\widehat y_t$ and $(a-b)_+\ge(a)_+-b$ for $b\ge 0$ to obtain
\[
(f(\widehat y_t)-f(\widetilde y_t))_+
\ge \left(-\delta\langle\nabla f(\widehat y_t),w\rangle-\frac{L}{2}\delta^2\|w\|^2\right)_+
\ge \delta(-\langle\nabla f(\widehat y_t),w\rangle)_+ - \frac{L}{2}\delta^2\|w\|^2.
\]
Since $w\sim\mathcal N(0,I_n)$ is independent of $(\mathcal F_t,z_t)$ while $\widehat y_t$ and $\mathcal A_t\cap\mathcal B_t$ are determined by $(\mathcal F_t,z_t)$, taking conditional expectations given $(\mathcal F_t,z_t)$, using $\mathbb E[\|w\|^2]=n$, and repeating the Gaussian calculation in \cref{eq:gaussian-projection-negative-part} yields
\begin{equation}
\mathbb E_t\bigl[(f(\widehat y_t)-f(\widetilde y_t))_+\mid z_t\bigr]
\ge \frac{3}{8}\delta\|\nabla f(\widehat y_t)\|-\frac{Ln}{2}\delta^2.
\label{eq:local-exploitation-lower-bound}
\end{equation}
Therefore, whenever $\mathcal A_t\cap\mathcal B_t$ occurs, combining \cref{eq:coupled-decrease-decomposition,eq:local-exploitation-lower-bound} with \cref{lem:large-step-local-decrease} yields
\begin{equation*}
\begin{split}
\mathbb E_t\bigl[(f(x_t)-f(\widetilde y_t))_+\mid z_t\bigr]
&\overset{\cref{eq:coupled-decrease-decomposition}}{\ge} \mathbb E_t\bigl[(f(\widehat y_t)-f(\widetilde y_t))_+\mid z_t\bigr] - (f(\widehat y_t)-f(y_t))_+ \\
&\overset{\cref{eq:local-exploitation-lower-bound}}{\ge} \frac{3}{8}\delta\|\nabla f(\widehat y_t)\| - \frac{Ln}{2}\delta^2 - (f(\widehat y_t)-f(y_t))_+ \\
&\overset{\cref{eq:intermediate-gradient-bound}}{\ge} \frac{3}{8}\delta\left(\|\nabla f(y_t)\| - \frac{\epsilon}{64}\right) - \frac{Ln}{2}\delta^2 - (f(\widehat y_t)-f(y_t))_+ \\
&\overset{\cref{eq:intermediate-objective-bound}}{\ge} \frac{3}{8}\delta\left(\|\nabla f(y_t)\| - \frac{\epsilon}{64}\right) - \frac{Ln}{2}\delta^2 - \left(\frac{5}{64}\delta\|\nabla f(y_t)\| + \frac{41}{256}\delta\epsilon\right) \\
&\overset{\cref{eq:setting-of-delta}}{=} \frac{19}{64}\delta\|\nabla f(y_t)\| - \frac{43}{256}\delta\epsilon \\
&\overset{\mathcal A_t}{\ge} \frac{33}{256}\delta\epsilon
\ge \frac{1}{8}\delta\epsilon
\overset{\cref{eq:setting-of-delta}}{=} \frac{\epsilon^2}{2048Ln}.
\end{split}
\end{equation*}
Substituting this bound into \cref{eq:large-step-tower-reduction} and using \cref{eq:typical-event-probability}, we obtain
\[
\begin{aligned}
\mathbb E_t[f(x_t)-f(x_{t+1})]
&\ge\frac{\epsilon^2}{2048Ln}\mathbb P_t\{\mathcal A_t\cap\mathcal B_t\}\\
&\ge\frac{\epsilon^2}{2048Ln}
\left(\mathbb P_t\{\mathcal A_t\}-\mathbb P_t\{\bar{\mathcal B}_t\}\right)_+\\
&\overset{\cref{eq:typical-event-probability}}\ge
\frac{\epsilon^2}{2048Ln}\left(\mathbb P_t\{\mathcal A_t\}-\frac1{10}\right)_+,
\end{aligned}
\]
where $\bar{\mathcal B}_t$ denotes the complement of $\mathcal B_t$. This proves \cref{eq:large-step-expected-decrease}.
\end{proof}

\section{\texorpdfstring{Proof of \cref{lem:conditional-lyapunov-drift}}{Proof of Lemma 5}}
\label{app:conditional-drift-proof}

\begin{proof}
By the definitions of $C_\eta$ and $k_\epsilon$ in \cref{eq:uniform-drift-constant},
\begin{equation}
k_\epsilon=\min\left\{\frac{\epsilon^2 e^{-\eta}}{576Ln},\;\frac{\epsilon^2}{20480Ln}\right\}.
\label{eq:keps-min-form}
\end{equation}
By \cref{eq:lyapunov-function} and $\|\nabla f(x_t)\|\ge\epsilon$ (which implies $\mathbb E_t[\mathbb I\{\|\nabla f(x_{t+1})\|\ge\epsilon\}-\mathbb I\{\|\nabla f(x_t)\|\ge\epsilon\}]=-\mathbb P_t\{\|\nabla f(x_{t+1})\|<\epsilon\}$), the expected one-step change decomposes as
\begin{equation}
\begin{aligned}
\mathbb E_t[V_{t+1}-V_t]
={}&-\mathbb E_t[f(x_t)-f(x_{t+1})]
+\frac{10k_\epsilon}{\eta}\mathbb E_t\left[\left|\log\frac{\sigma_{t+1}}{\sigma_\epsilon^*}\right|-\left|\log\frac{\sigma_t}{\sigma_\epsilon^*}\right|\right]\\
&-10k_\epsilon\mathbb P_t\{\|\nabla f(x_{t+1})\|<\epsilon\}.
\end{aligned}
\label{eq:lyapunov-drift-decomposition}
\end{equation}
We establish \cref{eq:conditional-lyapunov-drift} by bounding \cref{eq:lyapunov-drift-decomposition} across the three step-size regimes defined in \cref{eq:step-size-regimes}.

\textbf{Small step-size regime ($\sigma_t\le\sigma_\epsilon^-$).} Since $\sigma_t\le\sigma_\epsilon^-$ and $\|\nabla f(x_t)\|\ge\epsilon$, \cref{lem:small-step-success} applies. By \cref{eq:step-size-update,eq:step-size-thresholds,eq:reference-step-size}, we also have $\sigma_t\le\sigma_\epsilon^-<\sigma_\epsilon^*$ and $\sigma_{t+1}\le\sigma_t e^{4\eta/5}\le\sigma_\epsilon^- e^{4\eta/5}\overset{\cref{eq:threshold-separation}}<\sigma_\epsilon^+ e^{-\eta/5}=\sigma_\epsilon^*$, so $\bigl|\log(\sigma_{t+1}/\sigma_\epsilon^*)\bigr|-\bigl|\log(\sigma_t/\sigma_\epsilon^*)\bigr|=-(\log\sigma_{t+1}-\log\sigma_t)$. Substituting this into \cref{eq:lyapunov-drift-decomposition}, using $f(x_t)-f(x_{t+1})\ge 0$, $-10k_\epsilon\mathbb P_t\{\|\nabla f(x_{t+1})\|<\epsilon\}\le 0$, and \cref{eq:small-step-log-step-drift} of \cref{lem:small-step-success}, gives
\[
\mathbb E_t[V_{t+1}-V_t]
\overset{\cref{eq:lyapunov-drift-decomposition}}{\le}-\frac{10k_\epsilon}{\eta}\mathbb E_t[\log\sigma_{t+1}-\log\sigma_t]
\overset{\cref{eq:small-step-log-step-drift}}\le-\frac{10k_\epsilon}{\eta}\cdot\frac{\eta}{10}
=-k_\epsilon.
\]

\textbf{Intermediate step-size regime ($\sigma_\epsilon^-<\sigma_t<\sigma_\epsilon^+$).} We bound the first two terms in \cref{eq:lyapunov-drift-decomposition} separately. For the first term, since $\|\nabla f(x_t)\|\ge\epsilon$ and $\sigma_\epsilon^-<\sigma_t<\sigma_\epsilon^+$, \cref{eq:expected-objective-decrease-bound} of \cref{lem:one-step-objective-decrease} guarantees positive expected decrease, which is uniformly bounded below using $\sigma_t>\sigma_\epsilon^-$:
\[
\mathbb E_t[f(x_t)-f(x_{t+1})]
\overset{\cref{eq:expected-objective-decrease-bound}}\ge\frac{Ln}{2}\sigma_t\left(\frac{3\epsilon}{4Ln}-\frac{\epsilon}{4Ln}\right)
=\frac{\sigma_t\epsilon}{4}
\overset{\cref{eq:step-size-thresholds}}>\frac{\epsilon^2 e^{-\eta}}{64Ln}
\overset{\cref{eq:keps-min-form}}\ge9k_\epsilon.
\]
For the second term, the triangle inequality and $\log\sigma_{t+1}-\log\sigma_t\in[-\eta/5,4\eta/5]$ from \cref{eq:step-size-update} yield $\bigl|\log(\sigma_{t+1}/\sigma_\epsilon^*)\bigr|-\bigl|\log(\sigma_t/\sigma_\epsilon^*)\bigr|\le|\log\sigma_{t+1}-\log\sigma_t|\le\frac{4\eta}{5}$, so the step-size penalty increases by at most $8k_\epsilon$. Substituting into \cref{eq:lyapunov-drift-decomposition} gives
\[
\begin{aligned}
\mathbb E_t[V_{t+1}-V_t]
&\le -9k_\epsilon+\frac{10k_\epsilon}{\eta}\cdot\frac{4\eta}{5}
-10k_\epsilon\mathbb P_t\{\|\nabla f(x_{t+1})\|<\epsilon\}\\
&\le -9k_\epsilon+8k_\epsilon=-k_\epsilon.
\end{aligned}
\]

\textbf{Large step-size regime ($\sigma_t\ge\sigma_\epsilon^+$).} Here $\|\nabla f(x_t)\|\ge\epsilon$ and $\sigma_t\ge\sigma_\epsilon^+$, so \cref{lem:large-step-decrease} applies. By \cref{eq:step-size-update,eq:reference-step-size}, both $\sigma_t>\sigma_\epsilon^*$ and $\sigma_{t+1}\ge\sigma_t e^{-\eta/5}\ge\sigma_\epsilon^+ e^{-\eta/5}=\sigma_\epsilon^*$, so $\bigl|\log(\sigma_{t+1}/\sigma_\epsilon^*)\bigr|-\bigl|\log(\sigma_t/\sigma_\epsilon^*)\bigr|=\log\sigma_{t+1}-\log\sigma_t$. Substituting this and \cref{eq:exact-log-step-drift} of \cref{lem:one-step-objective-decrease} into \cref{eq:lyapunov-drift-decomposition} gives
\[
\mathbb E_t[V_{t+1}-V_t]
=-\mathbb E_t[f(x_t)-f(x_{t+1})]
+10k_\epsilon\left(\mathbb P_t\{f(x_{t+1})<f(x_t)\}-\frac{1}{5}\right)
-10k_\epsilon\mathbb P_t\{\|\nabla f(x_{t+1})\|<\epsilon\}.
\]
Since $\|\nabla f(x_t)\|\ge\epsilon$, any iteration ending with $\|\nabla f(x_{t+1})\|<\epsilon$ must accept the offspring ($x_{t+1}=y_t$ with $f(y_t)<f(x_t)$), so the conditional success probability splits into the troublesome-success probability ($\mathcal A_t$ in \cref{eq:troublesome-success-event}) and the hitting probability:
\[
\mathbb P_t\{f(x_{t+1})<f(x_t)\}
=\mathbb P_t\{\mathcal A_t\}+\mathbb P_t\{\|\nabla f(x_{t+1})\|<\epsilon\}.
\]
Substituting this identity into the preceding expression cancels the two hitting probability terms and gives
\[
\mathbb E_t[V_{t+1}-V_t]
=-\mathbb E_t[f(x_t)-f(x_{t+1})]
+10k_\epsilon\left(\mathbb P_t\{\mathcal A_t\}-\frac15\right).
\]
By \cref{eq:large-step-expected-decrease} and $\epsilon^2/(2048Ln)\ge 10k_\epsilon$ from \cref{eq:keps-min-form},
\[
\begin{aligned}
\mathbb E_t[V_{t+1}-V_t]
&\le -10k_\epsilon\left(\mathbb P_t\{\mathcal A_t\}-\frac1{10}\right)_+
+10k_\epsilon\left(\mathbb P_t\{\mathcal A_t\}-\frac15\right)\\
&\le 10k_\epsilon\left(\frac1{10}-\frac15\right)=-k_\epsilon.
\end{aligned}
\]
Combining all three regimes establishes \cref{eq:conditional-lyapunov-drift}.
\end{proof}

\section{\texorpdfstring{Proof of \cref{thm:almost-sure-gradient-liminf}}{Proof of Theorem 1}}
\label{app:thm1-proof}

\begin{proof}

\textbf{Step 1: Expected iteration complexity.}

Fix $\epsilon>0$. By \cref{eq:first-hitting-time}, for every integer $t\ge 0$ we have
\[
\{\tau_\epsilon>t\}=\{\|\nabla f(x_0)\|\ge\epsilon\}\cap\cdots\cap\{\|\nabla f(x_t)\|\ge\epsilon\},
\]
so the event $\{\tau_\epsilon>t\}$ depends only on the history $\mathcal F_t$ and implies $\|\nabla f(x_t)\|\ge\epsilon$.

Recall the stopped process $M_t$ in \cref{eq:stopped-estimator}.
Note that the objective boundedness (\cref{ass:lower-bound}), the solution acceptance rule \cref{eq:position-and-step-size-update}, and the step-size adaptation rule \cref{eq:step-size-update} imply that $M_t$ has a deterministic finite upper bound for any $t$.
Therefore, $M_t$ is integrable. 

Now we investigate the dynamics of $M_t$.
In the case of $\tau_\epsilon > t$, i.e., we have not reached an $\epsilon$-stationary solution, we have trivially $\min\{t,\tau_\epsilon\} = t, \min\{t+1,\tau_\epsilon\}=t+1$ and hence 
 $M_{t+1}-M_t=1+\frac{1}{k_\epsilon}(V_{t+1}-V_t)$. By contrast, when $\tau_\epsilon\le t$, we have already found an $\epsilon$-stationary solution in the first $t$ iterations. In this case, $\min\{t,\tau_\epsilon\}=\min\{t+1,\tau_\epsilon\}=\tau_\epsilon$, and hence $M_{t+1} = M_t$ remains unchanged by design.
Combining both cases yields
\[
M_{t+1}-M_t
=\mathbb I\{\tau_\epsilon>t\}\left(1+\frac{1}{k_\epsilon}(V_{t+1}-V_t)\right).
\]
Taking conditional expectations given $\mathcal F_t$ and applying \cref{eq:conditional-lyapunov-drift} of \cref{lem:conditional-lyapunov-drift} gives
\[
\mathbb E_t[M_{t+1}-M_t]
=\mathbb I\{\tau_\epsilon>t\}\left(1+\frac{1}{k_\epsilon}\mathbb E_t[V_{t+1}-V_t]\right)
\overset{\cref{eq:conditional-lyapunov-drift}}\le \mathbb I\{\tau_\epsilon>t\}(1-1)=0.
\]
Taking expectations via the tower property thus yields 
\[
\mathbb E[M_{t+1}]\le\mathbb E[M_t] \text{ for all } t \ge 0.
\]
Hence, for any positive integer $T$, chaining this inequality and using $V_{\min\{T,\,\tau_\epsilon\}}\ge 0$ gives
\begin{equation}
\mathbb E[\min\{T,\,\tau_\epsilon\}]
\le \mathbb E[M_T]
\le \cdots
\le \mathbb E[M_0]
= M_0
=\frac{V_0}{k_\epsilon}.
\label{eq:stopped-potential-bound}
\end{equation}
Letting $T\to\infty$ and applying the monotone convergence theorem yields $\mathbb E[\tau_\epsilon]\le\frac{V_0}{k_\epsilon}$. Expanding $V_0$ then gives
\[
\begin{split}
\mathbb E[\tau_\epsilon]
&\le \frac{V_0}{k_\epsilon} \\
&\overset{\cref{eq:lyapunov-function}}\le \frac{1}{k_\epsilon}\left(\Delta_0+\frac{10k_\epsilon}{\eta}\left|\log\frac{\sigma_0}{\sigma_\epsilon^*}\right|+10k_\epsilon\right) \\
&\overset{\cref{eq:uniform-drift-constant}}= C_\eta\frac{nL\Delta_0}{\epsilon^2}+\frac{10}{\eta}\left|\log\frac{\sigma_0}{\sigma_\epsilon^*}\right|+10 \\
&\overset{\cref{eq:reference-step-size}}= C_\eta\frac{nL\Delta_0}{\epsilon^2}+\frac{10}{\eta}\left|\log\frac{4Ln\sigma_0}{\epsilon}+\frac{\eta}{5}\right|+10 \\
&\le C_\eta\frac{nL\Delta_0}{\epsilon^2}+\frac{10}{\eta}\left|\log\frac{4Ln\sigma_0}{\epsilon}\right|+12,
\end{split}
\]
which establishes \cref{eq:expected-iteration-complexity} for all $x_0\in\mathbb R^n$ and $\sigma_0>0$.

\textbf{Step 2: Almost-sure subsequential convergence.}

By \cref{eq:expected-iteration-complexity} and Markov's inequality, $\mathbb P\{\tau_\epsilon<\infty\}=1$ for every initial state $(x_0,\sigma_0)\in\mathbb R^n\times(0,\infty)$ and every $\epsilon>0$. Fix any integers $N\ge 0$ and $m\ge 1$. By \crefrange{eq:gaussian-trial-point}{eq:step-size-update}, the iterate pair $\{(x_t,\sigma_t)\}_{t\ge 0}$ forms a time-homogeneous Markov chain with $\sigma_N>0$: conditioned on $\mathcal F_N$, the post-$N$ sequence $\{(x_{N+j},\sigma_{N+j})\}_{j\ge 0}$ has the same distribution as a run initialized at $(x_N,\sigma_N)$. Applying $\mathbb P\{\tau_{1/m}<\infty\}=1$ to the initial state $(x_N,\sigma_N)$ therefore gives
\[
\mathbb P\bigl\{\exists\, t\ge N:\|\nabla f(x_t)\|<1/m \mid \mathcal F_N\bigr\}=1,
\]
and taking expectations via the tower property yields $\mathbb P\{\exists\, t\ge N:\|\nabla f(x_t)\|<1/m\}=1$. Since $\|\nabla f(x_t)\|\ge 0$ and a countable intersection of probability-one events has probability one, we obtain
\[
\mathbb P\left\{\liminf_{t\to\infty}\|\nabla f(x_t)\|=0\right\}
=\mathbb P\left\{\bigcap_{m\ge 1}\bigcap_{N\ge 0}\bigl\{\exists\, t\ge N:\|\nabla f(x_t)\|<1/m\bigr\}\right\}
=1,
\]
which proves \cref{eq:almost-sure-gradient-liminf}.

\end{proof}

\section{\texorpdfstring{Proof of \cref{thm:pl-linear-convergence}}{Proof of Theorem 2}}
\label{app:pl-proof}

\begin{proof}
\textbf{Step 1: Expected hitting time.}
Write $\Delta_t:=f(x_t)-f_*$ and fix $0<\epsilon\le\Delta_0$. We count the iterations before the objective gap first falls below $\epsilon$:
\begin{equation}
\mathbb E[\tau_\epsilon^f]
=\mathbb E\left[\sum_{t=0}^{\infty}\mathbb I\{t<\tau_\epsilon^f\}\right]
=\sum_{t=0}^{\infty}\mathbb P\{t<\tau_\epsilon^f\},
\label{eq:pl-count}
\end{equation}
where the second equality follows from the monotone convergence theorem since the indicators are nonnegative.
This sum is finite. Indeed, $\|\nabla f(x_t)\|<\sqrt{2\mu\epsilon}$ implies $\Delta_t<\epsilon$ by \cref{eq:pl-condition}. Thus
\[
\mathbb E[\tau_\epsilon^f]\le\mathbb E[\tau_{\sqrt{2\mu\epsilon}}]
\overset{\cref{eq:expected-iteration-complexity}}<\infty.
\]
To obtain the logarithmic bound in \cref{eq:pl-expected-complexity}, we now apply \cref{lem:conditional-lyapunov-drift} at a tolerance that depends on the current gap.

\textbf{One-step bound.}
For $t<\tau_\epsilon^f$, we have $\Delta_t\ge\epsilon$. Choose the gradient tolerance in \cref{lem:conditional-lyapunov-drift} as $\epsilon_t:=\sqrt{\mu\Delta_t}$, so that
\[
\|\nabla f(x_t)\|\overset{\cref{eq:pl-condition}}\ge\sqrt{2\mu\Delta_t}>\epsilon_t,
\qquad
k_{\epsilon_t}\overset{\cref{eq:uniform-drift-constant}}=\frac{\mu\Delta_t}{C_\eta Ln}.
\]
Let $s_t:=\sigma_{\epsilon_t}^*=\sqrt{\mu\Delta_t}\,e^{-\eta/5}/(4Ln)$ and denote the decrease in the log step-size deviation relative to $s_t$ by
\[
D_t:=\left|\log\frac{\sigma_t}{s_t}\right|-\left|\log\frac{\sigma_{t+1}}{s_t}\right|.
\]
Given $\mathcal F_t$, the tolerance $\epsilon_t$ is fixed. Applying \cref{lem:conditional-lyapunov-drift} with this same tolerance at both ends of the step gives
\begin{equation}
\begin{split}
1
&\overset{\cref{eq:conditional-lyapunov-drift}}\le
\frac{\mathbb E_t[V_t-V_{t+1}]}{k_{\epsilon_t}}\\
&\overset{\cref{eq:lyapunov-function}}=
\mathbb E_t\left[
C_\eta\frac{nL}{\mu}\frac{\Delta_t-\Delta_{t+1}}{\Delta_t}
+\frac{10}{\eta}D_t
+10\,\mathbb I\{\|\nabla f(x_{t+1})\|<\epsilon_t\}
\right].
\end{split}
\label{eq:pl-expanded-drift}
\end{equation}
We bound the indicator in \cref{eq:pl-expanded-drift} by the relative objective decrease. If $\|\nabla f(x_{t+1})\|<\epsilon_t$, then
\[
\Delta_{t+1}\overset{\cref{eq:pl-condition}}\le
\frac{\|\nabla f(x_{t+1})\|^2}{2\mu}
<\frac{\epsilon_t^2}{2\mu}=\frac{\Delta_t}{2}.
\]
Hence the indicator equals $1$ and $(\Delta_t-\Delta_{t+1})/\Delta_t>1/2$.
If $\|\nabla f(x_{t+1})\|\ge\epsilon_t$, the indicator equals $0$ and $(\Delta_t-\Delta_{t+1})/\Delta_t\ge0$ by \cref{eq:position-and-step-size-update}. In both cases,
\begin{equation}
\mathbb I\{\|\nabla f(x_{t+1})\|<\epsilon_t\}
\le 2\frac{\Delta_t-\Delta_{t+1}}{\Delta_t}.
\label{eq:pl-indicator-bound}
\end{equation}
Substituting \cref{eq:pl-indicator-bound} into \cref{eq:pl-expanded-drift} yields
\begin{equation}
1\le\mathbb E_t\left[
\left(C_\eta\frac{nL}{\mu}+20\right)\frac{\Delta_t-\Delta_{t+1}}{\Delta_t}
+\frac{10}{\eta}D_t\right].
\label{eq:pl-step-bound}
\end{equation}

\textbf{Summation up to the hitting time.}
Since $\{t<\tau_\epsilon^f\}=\{\Delta_t\ge\epsilon\}$ is determined by $\mathcal F_t$, multiplying \cref{eq:pl-step-bound} by $\mathbb I\{t<\tau_\epsilon^f\}$ and taking expectations gives, by the tower property,
\[
\mathbb P\{t<\tau_\epsilon^f\}
\le\mathbb E\left[\mathbb I\{t<\tau_\epsilon^f\}
\left(\left(C_\eta\frac{nL}{\mu}+20\right)\frac{\Delta_t-\Delta_{t+1}}{\Delta_t}
+\frac{10}{\eta}D_t\right)\right],
\]
where the integrand is set to zero for $t\ge\tau_\epsilon^f$.
The relative objective decreases are nonnegative, so we can again apply the monotone convergence theorem. For $D_t$, which can have either sign, the reverse triangle inequality and \cref{eq:step-size-update} give
\[
\mathbb E\left[\sum_{t=0}^{\tau_\epsilon^f-1}|D_t|\right]
\le\mathbb E\left[\sum_{t=0}^{\tau_\epsilon^f-1}\left|\log\frac{\sigma_{t+1}}{\sigma_t}\right|\right]
\le\frac{4\eta}{5}\mathbb E[\tau_\epsilon^f]<\infty.
\]
Thus we can interchange expectation and summation for both terms. Summing over $t\ge0$ and using \cref{eq:pl-count} gives
\begin{equation}
\mathbb E[\tau_\epsilon^f]\le
\left(C_\eta\frac{nL}{\mu}+20\right)
\mathbb E\left[\sum_{t=0}^{\tau_\epsilon^f-1}\frac{\Delta_t-\Delta_{t+1}}{\Delta_t}\right]
+\frac{10}{\eta}\mathbb E\left[\sum_{t=0}^{\tau_\epsilon^f-1}D_t\right].
\label{eq:pl-sum-bound}
\end{equation}

\textbf{Cumulative relative objective decrease.}
Since $\mathbb E[\tau_\epsilon^f]<\infty$ and $\epsilon\le\Delta_0$, we have $1\le\tau_\epsilon^f<\infty$ almost surely. We separate the last step in \cref{eq:pl-sum-bound} since $\Delta_{\tau_\epsilon^f}$ may be zero. For all earlier steps, $\Delta_{t+1}\ge\epsilon>0$, so we can apply $1-u\le-\log u$ with $u=\Delta_{t+1}/\Delta_t$. Thus
\begin{equation}
\begin{split}
\sum_{t=0}^{\tau_\epsilon^f-1}\frac{\Delta_t-\Delta_{t+1}}{\Delta_t}
&=\sum_{t=0}^{\tau_\epsilon^f-2}\left(1-\frac{\Delta_{t+1}}{\Delta_t}\right)
+1-\frac{\Delta_{\tau_\epsilon^f}}{\Delta_{\tau_\epsilon^f-1}}\\
&\le\sum_{t=0}^{\tau_\epsilon^f-2}\log\frac{\Delta_t}{\Delta_{t+1}}+1\\
&=\log\frac{\Delta_0}{\Delta_{\tau_\epsilon^f-1}}+1
\le\log\frac{\Delta_0}{\epsilon}+1,
\end{split}
\label{eq:pl-relative-sum}
\end{equation}
where the last inequality follows from $\Delta_{\tau_\epsilon^f-1}\ge\epsilon$ by \cref{eq:function-value-hitting-time}. An empty sum is understood to be zero.

\textbf{Cumulative change in the step-size deviation.}
The reference step size $s_t$ is nonincreasing since it is proportional to $\sqrt{\Delta_t}$. Grouping the terms with the same $\sigma_t$ and applying the triangle inequality gives
\begin{equation}
\begin{split}
\sum_{t=0}^{\tau_\epsilon^f-1}D_t
&=\left|\log\frac{\sigma_0}{s_0}\right|-\left|\log\frac{\sigma_{\tau_\epsilon^f}}{s_{\tau_\epsilon^f-1}}\right|
+\sum_{t=1}^{\tau_\epsilon^f-1}\left(\left|\log\frac{\sigma_t}{s_t}\right|-\left|\log\frac{\sigma_t}{s_{t-1}}\right|\right)\\
&\le\left|\log\frac{\sigma_0}{s_0}\right|
+\sum_{t=1}^{\tau_\epsilon^f-1}\log\frac{s_{t-1}}{s_t}\\
&=\left|\log\frac{\sigma_0}{s_0}\right|+\log\frac{s_0}{s_{\tau_\epsilon^f-1}}
=\left|\log\frac{\sigma_0}{s_0}\right|+\log\sqrt{\frac{\Delta_0}{\Delta_{\tau_\epsilon^f-1}}}\\
&=\left|\log\frac{\sigma_0}{s_0}\right|+\frac12\log\frac{\Delta_0}{\Delta_{\tau_\epsilon^f-1}}\\
&\le\left|\log\frac{4Ln\sigma_0}{\sqrt{\mu\Delta_0}}\right|+\frac{\eta}{5}
+\frac12\log\frac{\Delta_0}{\epsilon}.
\end{split}
\label{eq:pl-deviation-sum}
\end{equation}
Substituting \cref{eq:pl-relative-sum,eq:pl-deviation-sum} into \cref{eq:pl-sum-bound} gives \cref{eq:pl-expected-complexity} as follows.
\[
\begin{aligned}
\mathbb E[\tau_\epsilon^f]
&\le\left(C_\eta\frac{nL}{\mu}+20\right)\left(\log\frac{\Delta_0}{\epsilon}+1\right)
+\frac{10}{\eta}\left|\log\frac{4Ln\sigma_0}{\sqrt{\mu\Delta_0}}\right|+2
+\frac5\eta\log\frac{\Delta_0}{\epsilon}\\
&\le\left(C_\eta\frac{nL}{\mu}+\frac5\eta+20\right)\left(\log\frac{\Delta_0}{\epsilon}+1\right)
+\frac{10}{\eta}\left|\log\frac{4Ln\sigma_0}{\sqrt{\mu\Delta_0}}\right|+2.
\end{aligned}
\]

\textbf{Step 2: Almost-sure convergence.}
If $\Delta_0=0$, then $\Delta_t=0$ for all $t$. Otherwise, \cref{eq:pl-expected-complexity} gives $\mathbb P\{\tau_{\Delta_0/m}^f<\infty\}=1$ for every integer $m\ge1$. On the intersection of these probability-one events, monotonicity gives $0\le\lim_{t\to\infty}\Delta_t\le\Delta_0/m$ for every $m\ge1$, proving \cref{eq:pl-almost-sure-convergence}.
\end{proof}

\bibliographystyle{elsarticle-num}
\bibliography{main}

\end{document}